\documentclass[11pt]{article}

\usepackage[margin=1in]{geometry}
\usepackage{amsmath,amssymb,amsfonts,amsthm}
\usepackage{mathtools}
\usepackage{mathrsfs}

\usepackage[shortlabels]{enumitem}
\usepackage{microtype}

\usepackage{hyperref}
\hypersetup{
    colorlinks=true, 
    linktoc=all,     
    linkcolor=blue,  
}

\usepackage[nameinlink,capitalise]{cleveref}
\usepackage{xcolor}

\newtheorem{theorem}{Theorem}[section]
\newtheorem{lemma}[theorem]{Lemma}
\newtheorem{proposition}[theorem]{Proposition}

\theoremstyle{definition}
\newtheorem{definition}{Definition}[section]
\newtheorem{assumption}{Assumption}[section]
\theoremstyle{remark}
\newtheorem{remark}{Remark}[section]

\numberwithin{equation}{section}
\crefname{assumption}{Assumption}{Assumptions}
\crefname{corollary}{Corollary}{Corollaries}
\crefname{proposition}{Proposition}{Propositions}
\crefname{remark}{Remark}{Remarks}
\crefname{example}{Example}{Examples}

\newcommand{\R}{\mathbb{R}}
\newcommand{\E}{\mathbb{E}}
\newcommand{\D}{\mathcal{D}}

\newcommand{\F}{\mathcal{F}}
\newcommand{\Pcal}{\mathfrak{P}}

\newcommand{\Lcal}{\mathcal{L}}

\newcommand{\Sminus}{\mathcal{S}_{-}}
\newcommand{\Splus}{\mathcal{S}_{+}}

 \newcommand{\jet}{\mathscr{P}^{1,2,+}_{t,x}}

\newcommand{\Tr}{\operatorname{Tr}}
\newcommand{\one}{\mathbf{1}}
\newcommand{\dd}{\mathrm{d}}

\newcommand{\bmu}{\boldsymbol{\mu}}
\newcommand{\Flow}{C(\mathbb T; \mathcal P(\R^d))}
\newcommand{\LSC}{\operatorname{LSC}}
\newcommand{\USC}{\operatorname{USC}}

\definecolor{jade}{HTML}{00A86B}

\title{Characterization of Mean Field Equilibria   via Stochastic Duality}
\author{Erhan Bayraktar\thanks{\raggedright Department of Mathematics, University of
Michigan, Ann Arbor, USA.  Email:
\href{mailto:erhan@umich.edu}{\texttt{erhan@umich.edu}}.  Partially supported
by the National Science Foundation under grant DMS-2507940.}
\qquad Anran Hu\thanks{\raggedright Department of Industrial Engineering and Operations
Research, Columbia University, New York, USA.  Email:
\href{mailto:ah4277@columbia.edu}{\texttt{ah4277@columbia.edu}}.}
\qquad Yufei Zhang\thanks{\raggedright Department of Mathematics, Imperial College London,
London, United Kingdom.  Email:
\href{mailto:yufei.zhang@imperial.ac.uk}{\texttt{yufei.zhang@imperial.ac.uk}}.}}
\date{}

\hypersetup{
  pdftitle={Stochastic Duality},
  pdfauthor={Erhan Bayraktar, Anran Hu, and Yufei Zhang},
  pdfkeywords={mean field games, stochastic Perron method, stochastic duality, occupation measures, controlled martingale problems}
}

\begin{document}
\maketitle

\begin{abstract}

This paper develops a stochastic duality framework for characterizing all mean field equilibria (MFEs) in mean field games (MFGs) with controlled, possibly degenerate diffusions. We formulate the representative player's control problem over controlled martingale laws and introduce a dual problem over   measurable functions through a submartingale condition.
Within this primal-dual framework, we establish a new verification theorem for MFEs  with nonsmooth dual functions that may differ from the representative player’s value function. The theorem recovers existing verification results based on viscosity (sub)solutions, enables verification without computing the value function, and applies to MFGs with discontinuous data.

When the associated Hamilton–Jacobi-Bellman equations satisfy a viscosity comparison principle, 
the primal-dual system completely characterizes 
all MFEs through the unique viscosity solution.
We establish this characterization by proving strong duality via the stochastic Perron method. Examples demonstrate the importance of nonsmooth dual functions for characterizing MFEs with degenerate diffusion.

\end{abstract}


%



\section{Introduction}\label{sed:intro}

Mean field games (MFGs), introduced in \cite{huang2006large} and \cite{lasry2007mean}, provide a tractable framework for studying large-population stochastic differential games through the interaction between a representative player and the population distribution. 
A solution of an MFG is  a mean field equilibrium (MFE),  defined by two   conditions:  the {optimality condition}  requires the representative player to choose an optimal strategy given the population distribution, and the {consistency condition} requires the state distribution induced by that strategy to coincide with the prescribed population distribution.

A central question of   MFG theory is to  identify \emph{sufficient and necessary}  conditions that  characterize \emph{the set of   MFEs}. Such an analytical characterization provides criteria for verifying candidate equilibria and can guide the design of numerical methods for computing the full equilibrium set.

\paragraph{Classical characterizations of MFEs and their limitations.}

The classical PDE approach constructs MFEs through a coupled Hamilton–Jacobi–Bellman (HJB) and Fokker–Planck (FP) system \cite{huang2006large,lasry2007mean,cardaliaguet2019master}. Given a mean field flow, the HJB equation determines the representative player’s value function, whose spatial derivatives are used to select an optimal feedback control. The FP equation  describes the state distribution induced by that control and enforces consistency with the prescribed flow.

This HJB-FP approach requires a smooth value function, typically \(V\in C^{1,2}\), and generally provides only \emph{sufficient conditions} for an MFE. 
The smoothness enables the classical verification theorem to construct an optimal feedback control from the value function’s derivatives and verify its optimality via It\^o’s formula. Ensuring this regularity often requires strong structural assumptions
  such as uncontrolled, nondegenerate diffusion coefficients or a convex Hamiltonian \cite{huang2006large,cardaliaguet2019master}. The approach may also fail to capture equilibria when the value function lacks the required smoothness  or when an MFE cannot be induced by any strict feedback control \cite[Examples~6.1 and~6.2]{GuoHuZhangZhang2025}.

An alternative probabilistic approach replaces the HJB equation with backward stochastic differential equations   from the stochastic maximum principle \cite{carmona2013probabilistic,carmona2018probabilistic}. Although it  avoids the need for a classical HJB solution, deriving sufficient conditions for an MFE   still requires the convexity of the Hamiltonian and   terminal cost, which limits its applicability to general MFGs.

\paragraph{Primal-dual characterization of MFEs.}
Recently, \cite{GuoHuZhangZhang2025} introduced a   primal-dual  approach to characterizing MFEs. It reformulates the representative player's control problem as a linear program over occupation measures on the state-action space and characterizes optimal occupation measures through a dual linear program over smooth subsolutions of the     HJB equation. Under a strong duality condition, the resulting primal–dual system provides a \emph{necessary and sufficient} condition for a candidate to be an MFE.
This approach does not require convexity of the Hamiltonian, accommodates relaxed equilibria, and can construct MFEs even when the HJB equation admits no classical solution. 
Building on this framework, \cite{BayraktarEkrenVyZhang2026} develops a primal–dual Mirror–Prox algorithm for MFGs and establishes its convergence  under Lasry–Lions monotonicity.

Although the primal–dual approach in \cite{GuoHuZhangZhang2025} offers a promising framework for characterizing all MFEs, its restriction to smooth dual functions poses a key obstacle to establishing strong duality for general MFGs. In particular, the dual problem may fail to attain its supremum. To ensure dual attainment, \cite{GuoHuZhangZhang2025} assumes nondegenerate diffusion coefficients and sufficient regularity to guarantee classical solvability of the fixed-flow HJB equation, and hence \emph{a smooth value function}. However, for degenerate diffusions, as in deterministic MFGs, the HJB equation may admit only continuous viscosity solutions. In that case, the smooth dual class may contain no optimizer, preventing the primal–dual approach from characterizing MFEs. See Proposition~\ref{prop:example_degenrate} for a concrete example.

 This raises the natural question of   whether the primal–dual approach extends to MFGs with nonsmooth value functions and degenerate diffusions. More specifically:
\begin{description}
\item[Q1]  Can one establish a verification theorem for MFEs using nonsmooth  (possibly discontinuous) dual functions?
\item[Q2] Can one   characterize all MFEs within a viscosity-solution framework?
\end{description}

\paragraph{Our work.}

This paper develops a duality framework for finite-horizon MFGs with controlled diffusions. It extends the primal-dual verification of MFEs to universally measurable dual functions and characterizes all MFEs using viscosity solutions of the HJB equation, allowing for possibly degenerate diffusions.
Our contributions are threefold.

\begin{itemize}[wide, labelwidth=!, noitemsep, topsep=0pt]
\item
 We  identify a space of nonsmooth dual functions   that accommodates nonsmooth data and ensures dual attainment  even for degenerate diffusions. Allowing nonsmooth dual functions means that dual feasibility can no longer be expressed through a pointwise HJB inequality.
  We address this by first showing that the representative player’s problem is equivalent to a controlled martingale problem (Proposition \ref{prop:primal_equivalence}), which provides the primal formulation. We then introduce the corresponding dual class through a  stochastic feasibility condition
(Definition \ref{def:stochastic_duality}): each function is bounded above by the terminal cost, and, under every  admissible controlled martingale  law, its value    along the state process  plus the accumulated running cost forms a submartingale.
 This class extends the smooth HJB subsolutions of \cite{GuoHuZhangZhang2025}, where the submartingale condition is an integral counterpart to the pointwise HJB inequality. By avoiding   applying the state generator to the dual function, this condition imposes no smoothness requirement on the dual functions.

\item 
We establish  a nonsmooth verification theorem for MFEs with 
 universally  measurable      dual functions 
(Theorem~\ref{thm:verification-mfg}).
Specifically, 
 given
a mean field flow $\bmu^*=(\mu^*_t)_{t\in [0,T]}$, 
a controlled state process $X^*$ and a  policy $\gamma^*$,
let $P^*$ denote  the induced state-control law. If there exists a dual function $\psi^*$
 such that under the measure $P^*$, 
\begin{align}
\label{eq:verification_intro}
\psi^*(T,X_T)&=g(X_T,\mu^*_T),
\quad \textnormal{and} \quad 
 \left\{ \psi^*(t,X_t)+C^{\bmu^*}_{0,t}\right\}_{t\in [0,T]}
\;\textnormal{is a  martingale},
\end{align}
and $\mu_t^*=\mathcal L^{P^*}(X_t)$ for all $t\in [0,T]$, then   $\bmu^*$ is an equilibrium mean field flow, and $\gamma^*$ is an equilibrium policy.
Here,  $g$ is the terminal cost, and $C^{\bmu^*}_{0,t}$ is the accumulated running cost.

The verification theorem applies to MFGs with measurable coefficients. In Proposition~\ref{prop:ranking_game}, we apply it to mean field ranking games, in which payoffs depend on population quantiles, leading to discontinuous costs and value functions  \cite{BayraktarZhang2016RankMFG,BayraktarCvitanicZhang2019Tournament,BayraktarZhang2021TerminalRanking,ankirchner2024large}.

A key feature of our verification theorem is that the dual function \(\psi^*\) in \eqref{eq:verification_intro} can differ from     the representative player’s value function, unlike  
 the classical martingale optimality principle 
 in stochastic control, which  
 restricts $\psi^*$ to be the value function  (see e.g.~\cite{davis2005martingale,el2006aspects}).
This distinction has two  advantages: (i) First, it allows us to derive the verification theorem directly from the zero-duality-gap condition in the primal–dual formulation. 
By contrast,
deriving the classical martingale condition via the dynamic programming principle can require delicate measurable-selection arguments; see Remark \ref{rmk:martingale_condition}. (ii)  Second, our theorem offers greater flexibility in its application. We illustrate this by showing that it recovers as a special case the verification results in \cite{gozzi2005corrected, gozzi2010erratum}  based on \emph{viscosity subsolutions} of HJB equations  (Theorem~\ref{thm:viscosity_verification}). We further show 
in Section~\ref{sec:tracking_projected_dual}
that a single one-dimensional dual function can solve a family of multidimensional stochastic tracking problems, whereas  computing  the value functions generally involves solving multidimensional PDEs.

\item
We establish a necessary and sufficient characterization of all MFEs using the primal–dual system and the viscosity solution of the HJB equation, provided that a viscosity comparison principle holds for each fixed-flow HJB equation.
 Specifically, a triple $( X^*,\gamma^*, \bmu^*)$  is an MFE if and only if it satisfies \eqref{eq:verification_intro} and the mean field consistency condition with \(\psi^*\) given by the viscosity solution of the HJB equation associated with the   flow \(\bmu^*\). This result applies to MFGs with nonsmooth value functions, degenerate diffusion coefficients, and nonconvex Hamiltonians.

The key step is to prove the strong duality between the primal and dual formulations  (Proposition \ref{prop:dual_attainment}).
We do so by extending the stochastic Perron method developed for diffusion and control problems \cite{BayraktarSirbu2012,BayraktarSirbu2013} and for Dynkin games \cite{BayraktarSirbu2014Obstacle} to controlled martingale problems. This proof bypasses the dynamic programming principle and avoids delicate measurable-selection arguments.

We also provide an explicit example of a stochastic MFE with degenerate diffusion in which the value function is not differentiable and the dual supremum is not attained by any smooth dual function (Proposition~\ref{prop:example_degenrate}).  This illustrates the importance of removing smoothness requirements from the dual formulation when analyzing general MFGs.

\end{itemize}

\paragraph{Our approach and related work.}

Controlled martingale formulations of diffusion problems have been used to establish the existence of optimal stochastic controls \cite{nicole1987compactification,haussmann1990existence,kurtz1998existence,karoui2013capacities} and MFEs \cite{lacker2015mean}. In this paper, we adopt controlled martingale laws on path space as the primal formulation of the representative player's control problem. Unlike occupation measures used in classical linear programming formulations of MFGs \cite{BouveretDumitrescuTankov2020,dumitrescu2021control,dumitrescu2023linear,GuoHuZhangZhang2025}, which record only the time marginals of the state--action pair, controlled martingale laws preserve the joint history of the state and control, a feature that is important for the  stochastic Perron analysis of the dual problem.
The primal formulation alone, however, does not provide an analytical characterization of the set of MFEs. Introducing a dual problem and establishing strong duality are essential for obtaining such a characterization.

To analyze the dual problem, we extend the stochastic Perron method of \cite{BayraktarSirbu2013} to the relaxed controlled martingale formulation and use it to establish strong duality. The original purpose of the method in \cite{BayraktarSirbu2013} was to characterize the value functions of strong and weak control problems as the unique viscosity solution of the HJB equation. Specifically, both values lie between the lower and upper stochastic Perron envelopes, which coincide under   comparison, identifying both values with the unique viscosity solution. Although the weak formulation in \cite{BayraktarSirbu2013} allows the stochastic basis to vary, controls remain action-valued. In our formulation, we optimize over joint laws of the state and a relaxed control satisfying the controlled martingale problem. We extend the Perron argument to this setting   and show that the fixed-flow  value function attains the
dual maximum.
The Perron argument relies on the stability of admissible laws under continuation with a constant action and finite pasting at stopping times (Lemmas~\ref{lem:random_start_continuation} and~\ref{lem:finite_pasting}). These stability properties require continuation choices to depend on the state-control history up to the stopping time, motivating the use of history-dependent controls in our primal formulation.

Finally, the existing literature on duality approaches to MFGs focuses on potential games, whose equilibria can be studied through an associated optimal control problem. In this setting, duality methods have been used to  characterize  solutions to the  auxiliary control problem \cite{cardaliaguet2015mean,cardaliaguet2015second,lavigne2023generalized}.
In contrast, we consider general MFGs without a potential structure and develop a primal–dual characterization of the representative player’s optimal controls. This along   with the consistency condition   characterizes   all MFEs. Such characterizations have been established for discrete-time MFGs \cite{guo2024mf} and for  continuous-time  MFGs with nondegenerate diffusion coefficients \cite{GuoHuZhangZhang2025}. We extend this approach to MFGs with possibly degenerate diffusion coefficients, including deterministic MFGs.

\paragraph{Organization.}
Section~\ref{sec:setup} formulates the representative player's problem over controlled martingale laws. Section~\ref{sec:stochastic-weak-duality} introduces the stochastic dual and gives a sufficient condition for equilibrium under measurable data. Under continuity and comparison, Section~\ref{sec:strong_duality} uses the stochastic Perron method to prove dual attainment and the converse: every equilibrium satisfies the verification conditions with the fixed-flow value function as the dual optimizer. Section~\ref{appendix:subsolution_dual} illustrates the use of other dual functions in viscosity verification and stochastic tracking. Section~\ref{sec:proofs} collects the proofs.
We finish this section by introducing notation used throughout the paper.

\paragraph{Notation.}
For a Polish space $E$, denote by  $\mathcal B(E)$ and $\mathcal P(E)$  the Borel $\sigma$-algebra and the space of Borel probability measures on $E$, respectively. The space $\mathcal P(E)$ is equipped with the weak topology. For Polish spaces $E$ and $F$, denote by $\mathcal P(F|E)$   the set of Borel probability kernels from $E$ to $F$,
by $C(E;F)$   the space of continuous functions from $E$ to $F$, 
and  by $\delta_x$   the Dirac measure at $x\in E$.
We denote by $C_b(E)$ the space of bounded continuous functions on $E$, and by $C_b^{1,2}([0,T]\times\mathbb R^d)$ the space of bounded functions that are continuously differentiable in time and twice continuously differentiable in space, with bounded derivatives.
For a random variable $X$,
we denote its law under \(P\) by \(\mathcal L^P(X)\) and expectation under \(P\) by \(\mathbb E^P\). 

\section{MFGs  and   their controlled martingale formulation}\label{sec:setup}

In this section, we introduce a finite-horizon MFG in which the representative player optimizes over weak solutions of controlled SDEs with measurable coefficients under Markov controls, and establish an equivalent formulation of the representative player’s problem as a controlled martingale problem.

\subsection{Mathematical setup of MFGs}
\label{sec:mfg_formulation}

In the MFG,  a continuum of homogeneous players control diffusion processes whose dynamics and costs depend on the population's state distribution. Given a population flow, the representative player determines an optimal control by treating this flow as fixed. A mean field equilibrium (MFE) is reached when the distribution of the optimally controlled state process coincides with the given population flow.

Let $T>0$ be the terminal time, $\mathbb T=[0,T]$, and $A$ be the action space. The state dynamics of the representative player are specified by the drift coefficient $b:\mathbb T\times\R^d\times A\times\mathcal P(\R^d)\to\R^d$ and the diffusion coefficient $\sigma:\mathbb T\times\R^d\times A\times\mathcal P(\R^d)\to\R^{d\times d}$. The objective is determined by the running cost $f:\mathbb T\times\R^d\times A\times\mathcal P(\R^d)\to\R$ and the terminal cost $g:\R^d\times\mathcal P(\R^d)\to\R$. We impose the following measurability conditions.

\begin{assumption}\label{ass:measurable}
$A$ is a nonempty Polish space.
The functions $b,\sigma,f$, and $g$ are bounded and
Borel measurable.
\end{assumption}

A population flow $\bmu=(\mu_t)_{t\in\mathbb T}$  is a Borel measurable map from $\mathbb T$ into $\mathcal P(\R^d)$. Given such a flow, we consider a weak formulation of the representative player's control problem with relaxed Markov policies, as in \cite{GuoHuZhangZhang2025}. Let $\rho\in\mathcal P(\R^d)$ be the initial state distribution. Given an $\R^d$-valued process $X=(X_t)_{t\in\mathbb T}$ on some filtered probability space $(\tilde\Omega,\mathcal F,\mathbb F=(\mathcal F_t)_{t\in\mathbb T},\mathbb P)$ and a policy $\gamma\in\mathcal P(A | \mathbb T\times\R^d)$, we call $(X,\gamma)$ an admissible state--policy pair for the population flow $\bmu$, if $\mathcal L^{\mathbb P}(X_0)=\rho$ and $X$ is a weak solution of
\begin{equation}\label{eq:closed-sde}
\dd X_t
=
b^{\bmu,\gamma}(t,X_t)\dd t
+
\sqrt{\Sigma^{\bmu,\gamma}(t,X_t)}\dd W_t,
\end{equation}
where $W$ is a $d$-dimensional $\mathbb F$-Brownian motion on the probability space,
\begin{equation}\label{eq:control_coefficient}
b^{\bmu,\gamma}(t,x)
\coloneqq \int_A b(t,x,a,\mu_t)\gamma(\dd a | t,x), \qquad
\Sigma^{\bmu,\gamma}(t,x)
\coloneqq \int_A
[\sigma\sigma^{\mathsf T}](t,x,a,\mu_t)
\gamma(\dd a | t,x),
\end{equation}
and the square root in \eqref{eq:closed-sde} denotes the unique symmetric positive semidefinite square root.

Let $\mathcal A_{\rm M}(\bmu)$ be the set of all admissible state--policy pairs for the given population flow $\bmu$. Consider the following minimization problem:
\begin{equation}\label{eq:control_cost}
\tag{M}
\begin{aligned}
&\inf_{(X,\gamma)\in\mathcal A_{\rm M}(\bmu)}
J_{\rm M}^{\bmu}(X,\gamma),
\quad\textnormal{with}\\
&J_{\rm M}^{\bmu}(X,\gamma)
\coloneqq \E\left[
\int_0^T\int_A
f(t,X_t,a,\mu_t)\gamma(\dd a | t,X_t)\dd t
+g(X_T,\mu_T)
\right].
\end{aligned}
\end{equation}
Note that under Assumption \ref{ass:measurable}, $J_{\rm M}^{\bmu}(X,\gamma)$ is finite for any $(X,\gamma)\in\mathcal A_{\rm M}(\bmu)$. However, the set $\mathcal A_{\rm M}(\bmu)$ may be empty, and hence the infimum in \eqref{eq:control_cost} may be infinity.

An MFE is attained when the state process generated by the representative player's optimal control has marginal distribution flow $\bmu$. Since the state process has continuous paths, there is no loss of generality in restricting the equilibrium flow to $\bmu\in\Flow$.

\begin{definition}[Mean field equilibrium]\label{def:mfg-equilibrium}
Let $\bmu^*=(\mu_t^*)_{t\in\mathbb T}\in \Flow$ and $(X^*,\gamma^*)\in\mathcal A_{\rm M}(\bmu^*)$ be an admissible state--policy pair. We say that $(X^*,\gamma^*,\bmu^*)$ is a mean field equilibrium (MFE) if
\begin{enumerate}[label=\textup{(\roman*)},leftmargin=*]
\item $(X^*,\gamma^*)$ is optimal given the population flow $\bmu^*$:
$ 
J_{\rm M}^{\bmu^*}(X^*,\gamma^*)
=
\inf_{(X,\gamma)\in\mathcal A_{\rm M}(\bmu^*)}
J_{\rm M}^{\bmu^*}(X,\gamma);
$
\item $(X^*,\bmu^*)$ satisfies the consistency condition: for all $t\in \mathbb T$,
$ 
\mathcal L^{\mathbb P}(X_t^*)=\mu_t^*.
$ 
\end{enumerate}
\end{definition}

In the sequel, we establish sufficient and necessary conditions to characterize MFEs through a stochastic duality approach. Crucially, our characterization imposes no differentiability requirements on the value function or on solutions to the associated HJB equations, allowing us to characterize MFEs with nonsmooth cost functions and degenerate diffusion coefficients.

\subsection{Primal  formulation over controlled martingale laws}
\label{sec:primal_formulation}

In this   subsection, we study the representative player's control problem for a fixed population flow $\bmu$. We reformulate the original control problem \eqref{eq:control_cost} as a minimization over controlled martingale laws and show that this reformulation preserves optimal solutions, extending analogous results in \cite{lacker2015mean} to the setting of measurable coefficients.   
This equivalence lays the foundation for the duality-based characterization of MFEs developed in Sections~\ref{sec:stochastic-weak-duality} and~\ref{sec:strong_duality}.

Fix a population flow $\bmu \in \Flow$. Let $\mathcal V_A$ be the space of finite measures on $\mathbb T\times A$ with time marginal Lebesgue measure, endowed with the weak topology. 
Define the canonical space
$$\Omega\coloneqq C(\mathbb T;\R^d)\times\mathcal V_A,
$$ 
and write $(X,\Lambda)$ for the   coordinate process.  Write $\Lambda(\dd t,\dd a)=q_t(\dd a)\dd t$, where $q=(q_t)_{t\in\mathbb T}$ denotes an arbitrary disintegration of $\Lambda$. Throughout the paper, we use $\Lambda(\dd t,\dd a)$ and $q_t(\dd a)\dd t$ interchangeably whenever convenient, since all expressions involving $q$ are in terms of integration against $\Lambda$.

We equip 
 the space $\Omega$   with the following $\sigma$-algebras:
For all $t\in\mathbb T$, let $\mathcal F_t^0$ be the $\sigma$-algebra generated by $X_r$ and the restrictions  $\Lambda|_{[0,r]\times A}$ for $r\le t$, and let $\mathbb F^0\coloneqq(\mathcal F_t^0)_{t\in\mathbb T}$.
We call an $\mathbb F^0$-stopping time a canonical stopping time, and  denote by $\mathcal T_{0,T}$ the set of canonical stopping times taking values in $[0,T]$. 
For   $\tau\in\mathcal T_{0,T}$, let $\mathcal F_\tau^0$ denote the corresponding stopped $\sigma$-algebra. For $P\in\mathcal P(\Omega)$ and $\tau\in\mathcal T_{0,T}$, write $\mathcal F_\tau^P$ for the $P$-completion  of $\mathcal F_\tau^0$. 

To formulate the primal problem, 
let $\mathcal P_\rho^{\bmu}$ be the set of   laws $P\in \mathcal P(  \Omega)$ such that $\mathcal L^P(X_0)=\rho$ and, for every $\phi\in C_b^{1,2}(\mathbb T\times\R^d)$, the process
\begin{equation}\label{eq:martingale_problem}
M_t^\phi
\coloneqq
\phi(t,X_t)-\phi(0,X_0)
-\int_{[0,t]\times A}
\left(\partial_r\phi(r,X_r)
+\mathcal L^{\bmu,a}\phi(r,X_r)\right)
\Lambda(\dd r,\dd a),
\quad 0\le t\le T,
\end{equation}
is a $(P,\mathbb F^0)$-martingale, where for all $(t,x,a)\in\mathbb T\times\R^d\times A$,
\begin{equation}\label{eq:generator}
\mathcal L^{\bmu,a}\phi(t,x)
\coloneqq
b(t,x,a,\mu_t)^\mathsf T D_x\phi(t,x)
+\frac12\operatorname{Tr}
\left(
[\sigma  \sigma^\mathsf T](t,x,a,\mu_t)
D_x^2\phi(t,x)
\right).
\end{equation}
 For $\tau\le\theta$ in $\mathcal T_{0,T}$, set
$ 
 C_{\tau,\theta}^{\bmu}
\coloneqq
\int_{\tau}^{\theta}\int_A f(t,X_t,a,\mu_t)q_t(\dd a)\dd t.
$

Given $\mathcal P_\rho^{\bmu}$, the   primal formulation 
of the representative player's problem \eqref{eq:control_cost}
is 
\begin{equation}\label{eq:primal_problem}
\tag{P}
\inf_{P\in\mathcal P_\rho^{\bmu}}J^{\bmu}(P),
\quad
\textnormal{with}\quad
J^{\bmu}(P)
\coloneqq
\E^P\left[
C_{0,T}^{\bmu} 
+g(X_T,\mu_T)
\right],
\end{equation}
which optimizes over all admissible controlled martingale laws.


The following proposition shows the equivalence between the reformulation \eqref{eq:primal_problem} and \eqref{eq:control_cost}.

\begin{proposition}
\label{prop:primal_equivalence}
Suppose Assumption \ref{ass:measurable} holds. For every $P\in\mathcal P_\rho^{\bmu}$, there exists $(\widetilde X,\widetilde\gamma)\in\mathcal A_{\rm M}(\bmu)$ such that
$\mathcal L(\widetilde X_t)=P\circ X_t^{-1}$
for every $t\in\mathbb T$ and
$J_{\rm M}^{\bmu}(\widetilde X,\widetilde\gamma)=J^{\bmu}(P)$.
Conversely, every $(X,\gamma)\in\mathcal A_{\rm M}(\bmu)$ induces a law $P\in\mathcal P_\rho^{\bmu}$ with the same cost.

Consequently, the control problem \eqref{eq:control_cost} and the primal problem \eqref{eq:primal_problem} have the same value:
\[
\inf_{P\in\mathcal P_\rho^{\bmu}}J^{\bmu}(P)
=
\inf_{(X,\gamma)\in\mathcal A_{\rm M}(\bmu)}
J_{\rm M}^{\bmu}(X,\gamma),
\]
and the above constructions preserve optimality in both directions.
\end{proposition}

Proposition~\ref{prop:primal_equivalence} reduces the  representative player’s control problem \eqref{eq:control_cost}  to  the primal problem~\eqref{eq:primal_problem}.
In Sections~\ref{sec:stochastic-weak-duality} and~\ref{sec:strong_duality}, we will characterize its minimizers and, consequently, the MFEs
using a dual formulation.
This analysis requires formulating the primal problem over controlled martingale laws rather than state–action occupation measures as in \cite{BouveretDumitrescuTankov2020,dumitrescu2021control,dumitrescu2023linear,GuoHuZhangZhang2025}. 
Path-space laws retain the joint history of the state and control, allowing us to establish the stability of the admissible class at stopping times (Lemmas~\ref{lem:random_start_continuation} and~\ref{lem:finite_pasting}),
needed for the stochastic Perron analysis of the dual problem.
 In contrast,  occupation measures retain only the time marginals of the state–action pair, which are too restrictive for the Perron arguments.
 
The proof of Proposition \ref{prop:primal_equivalence} uses   the superposition principle of weak solutions to Fokker-Planck equations, following the approach of \cite{GuoHuZhangZhang2025}, and accommodates bounded measurable coefficients. By contrast, existing equivalence results typically impose stronger regularity assumptions, such as continuity of the system coefficients \cite{kurtz1998existence}, Lipschitz continuity in the state variable \cite{nicole1987compactification,lacker2015mean}, or nondegeneracy of the diffusion coefficient \cite{nicole1987compactification}.

\section{Nonsmooth verification theorem of MFEs via stochastic duality}
\label{sec:stochastic-weak-duality}

In this section, we introduce a dual formulation of the representative player’s primal minimization problem \eqref{eq:primal_problem}.  This dual problem is formulated as a maximization over measurable functions whose terminal values do not exceed the terminal cost, and whose cost‑adjusted value process is a submartingale under any  admissible martingale law. Combining  the primal and dual formulations yields a nonsmooth verification theorem for 
 MFEs.

\subsection{Formulation of dual problem}

Given a mean field flow $\bmu=(\mu_t)_{t\in \mathbb T}\in \Flow$,   
we  introduce  the   set of   dual functions for  the  primal 
problem \eqref{eq:primal_problem},
characterized by suitable submartingale conditions.


\begin{definition}
\label{def:stochastic_duality}
 The class   $\D^{\bmu}_\rho$ consists of  all bounded universally measurable functions
$\psi:\mathbb T\times\R^d\to\R$ satisfying  
$\psi(T,x)\le g(x,\mu_T)$ for all $x\in \R^d$, and for 
 all  $P\in \mathcal P_\rho^{\bmu} $ and  $\tau,\theta\in\mathcal T_{0,T}$
with $\tau\le\theta$,
\begin{equation}
\label{eq:stochastic_dual}
 \psi(\tau,X_\tau)
 \le
 \E^P\left[
   C^{\bmu}_{\tau,\theta}
 +\psi(\theta,X_\theta)
   \,\middle|\,\F_\tau^P
 \right],
 \quad P\text{-a.s.}
\end{equation}

\end{definition}

 \begin{remark}  

 The set $\D^{\bmu}_\rho$ imposes a family of  submartingale  constraints on $\psi$, indexed by admissible primal variables $P\in \mathcal P_\rho^{\bmu}$. 
 This enlarges the classical dual class
of bounded smooth HJB subsolutions
\cite{fleming1989convex,buckdahn2011stochastic,GuoHuZhangZhang2025}
in two respects. First, it replaces the pointwise HJB inequality
by stochastic constraints \eqref{eq:stochastic_dual},
and hence 
removes the differentiability requirement
on the dual variable. Second, it imposes   constraints  only
under     martingale laws with the prescribed
initial distribution $\rho$, localizing dual feasibility to the
state--control laws of the original MFG.   
Working with this enlarged dual class provides greater flexibility in constructing  MFEs through the duality approach (see Theorem~\ref{thm:verification-mfg}).

\end{remark}

Given $\D^{\bmu}_\rho$, the dual formulation  for the representative player's problem is given by 
\begin{equation}
\tag{D}
\label{eq:dual_max}
\sup_{\psi\in \D^{\bmu}_\rho } D_\rho(\psi),
\quad 
\textnormal{where 
$D_\rho(\psi)\coloneqq \int_{\R^d}\psi(0,x)\rho(\dd x).$} 
\end{equation}
 It is easy to see   that the value of the
dual problem \eqref{eq:dual_max} provides a lower bound for the value of the primal problem \eqref{eq:primal_problem}, known as \emph{the weak duality} between problems
\eqref{eq:primal_problem} and 
\eqref{eq:dual_max}.

\begin{proposition}
\label{prop:weak_duality_stochastic}
Suppose  Assumption~\ref{ass:measurable} holds and   $\bmu\in \Flow $. For all
$P\in \mathcal P_\rho^{\bmu} $ and 
$\psi\in \D^{\bmu}_\rho$,   
$ D_\rho(\psi)\le J^{\bmu}(P).$
Consequently,
\begin{equation}
    \label{eq:weak_duality}
    \sup_{\psi\in \D^{\bmu}_\rho }D_\rho(\psi)\le \inf_{P\in \mathcal P_\rho^{\bmu}}J^{\bmu}(P).
\end{equation}
\end{proposition}

\subsection{Nonsmooth verification theorems of MFEs}

Building on Proposition \ref{prop:weak_duality_stochastic}, the following theorem shows that if a pair   $(P,\psi)$ attains equality in \eqref{eq:weak_duality},
then $P$ is a minimizer of \eqref{eq:primal_problem}. 

\begin{proposition}
\label{prop:stochastic-verification}

Suppose  Assumption~\ref{ass:measurable} holds and   $\bmu\in \Flow $. If    
$P^*\in \mathcal P_\rho^{\bmu} $ and 
$\psi^*\in \D^{\bmu}_\rho$ satisfy 
\begin{equation}
\label{eq:no_duality}
J^{\bmu}(P^*)=D_\rho(\psi^*),
\end{equation}
then $P^*$ and $\psi^*$ are the optimal solutions to the primal and dual problems, respectively:
$$
P^* \in \arg\min_{P\in \mathcal P_\rho^{\bmu} }J^{\bmu}(P), \quad 
\psi^*\in \arg\max_{\psi\in \D^{\bmu}_\rho }D_\rho(\psi).
$$
Moreover,  Condition \eqref{eq:no_duality} is equivalent to the following stochastic complementarity condition: 
\begin{equation}\label{eq:terminal-contact}
 \psi^*(T,X_T)=g(X_T,\mu_T)\quad P^*\text{-a.s.},
\end{equation}
and, for all stopping times
$\tau,\theta\in \mathcal T_{0,T}$ with 
$\tau\le\theta$,
\begin{equation}\label{eq:martingale-system}
 \psi^*(\tau,X_\tau)
 =
  \E^{P^*}\left[
   C^{\bmu}_{\tau,\theta}
 +\psi^*(\theta,X_\theta)
   \,\middle|\,\F_\tau^{P^*}
 \right],
 \quad P^*\text{-a.s.}
\end{equation}

\end{proposition}

\begin{remark}[Distinction from classical martingale condition] 
\label{rmk:martingale_condition}

Proposition~\ref{prop:stochastic-verification} relaxes  the classical martingale
condition in stochastic control \cite{davis2005martingale,el2006aspects} by allowing the dual functions to  differ from the value function.
This simplifies the proof, since the
martingale property follows directly from the vanishing primal--dual gap.

Indeed, the classical martingale optimality principle focuses primarily on  the optimal value process and states that, under suitable conditions, this process  augmented by the accumulated running cost  is a martingale under an optimal control. For controlled diffusion problems, this property can be established under smoothness assumptions on the value function \cite{hernandez2019martingale}, or using the dynamic programming principle \cite{karoui2013capacities}. The latter approach,  however,   requires delicate measurable-selection arguments to verify  that   the admissible control system is closed under conditioning and concatenation at stopping times.

Proposition~\ref{prop:stochastic-verification} derives the martingale condition through a direct duality argument. By allowing dual functions more general than the value function, it yields a simpler proof that does not rely on a dynamic programming principle or measurable-selection arguments. It also applies to  universally measurable dual functions without imposing differentiability.

\end{remark}

\begin{remark}[Flexibility in the choice of dual function]
\label{rmk:choice_dual_function}

Allowing the dual function to differ from the value function gives
greater flexibility in applying Proposition~\ref{prop:stochastic-verification}.
To illustrate this flexibility, we show in
Theorem~\ref{thm:viscosity_verification} that the verification result
in \cite[Theorem~4.1]{gozzi2005corrected}, based on \emph{viscosity
subsolutions} of HJB equations, is a special case of
Proposition~\ref{prop:stochastic-verification}.
Moreover,  
in Section~\ref{sec:tracking_projected_dual}, we illustrate the
computational advantage by using a common dual function to solve a family of multidimensional stochastic tracking problems.
This dual function differs from each corresponding value function
 almost everywhere. Computing it requires solving only a 
one-dimensional PDE, whereas computing the value functions  generally involves solving PDEs on the full
multidimensional state space.

\end{remark}

We further provide  a primal–dual verification theorem for MFEs. It  is obtained by combining the primal–dual optimality condition for the representative player from 
Proposition 
\ref{prop:stochastic-verification}  with the consistency between   the mean field flow  $\bmu$ and the marginal law of $P^*$. 

 \begin{theorem}
 \label{thm:verification-mfg}
     Suppose  Assumption~\ref{ass:measurable} holds. Let   $\bmu^*\in \Flow $,     $P^*\in \mathcal P_\rho^{\bmu^*} $ and 
$\psi^*\in \D^{\bmu^*}_\rho$ satisfy 
\begin{enumerate}[label=\textup{(\roman*)},leftmargin=*]
    \item 
    \label{item:complementarity}
    stochastic complementarity along $\bmu^*$: $\psi^*(T,X_T)=g(X_T,\mu^*_T)$, $ P^*\text{-a.s.}$, and for 
    stopping times
$\tau,\theta\in \mathcal T_{0,T}$ with 
$\tau\le\theta$,
$  \psi^*(\tau,X_\tau)
 =
  \E^{P^*}\left[
   C^{\bmu^*}_{\tau,\theta}
 +\psi^*(\theta,X_\theta)
   \,\middle|\,\F_\tau^{P^*}
 \right]$,
 $ P^*\text{-a.s.}$ 
 \item 
 \label{item:consistency_P_mu}
 consistency between $\bmu^*$ and $P^*$:  $\mu^*_t=\mathcal{L}^{P^*}(X_t)$ for all $t\in \mathbb T$.
\end{enumerate}
Then there exists 
a   process $ X^*$  
 such that 
 $(X^*, \gamma^*, \bmu^*)\in \mathcal A_{\rm M}(\bmu^*)\times \Flow$ is an MFE,
 with $\gamma^*\in \mathcal P(A|\mathbb T\times \R^d)$ being a disintegration kernel of $\xi^{P^*}$ given by
 $$
 \xi^{P^*} (C)= \E^{P^*}\left[\int_0^T\int_A
       \one_C(t,X_t,a)q_t(\dd a)\dd t\right], \quad \forall C\in \mathcal B(\mathbb T\times \R^d\times A).
 $$

 \end{theorem}

 Theorem~\ref{thm:verification-mfg}   generalizes the primal-dual verification theorem in \cite{GuoHuZhangZhang2025} from smooth dual functions to measurable dual functions. 
If $\psi^*$ is a classical smooth HJB subsolution, then It\^o's formula and stochastic complementarity imply that the residual $\partial_t\psi^*(t,x)+\mathcal L^{\bmu^*,a}\psi^*(t,x)+f(t,x,a,\mu_t^*)$ vanishes for $\xi^{P^*}$-almost every $(t,x,a)$, recovering the complementarity condition in \cite[Corollary 4.6]{GuoHuZhangZhang2025}.

 \subsection{Example:   mean field ranking  games}
 \label{sec:verification_ranking_game}

Theorem~\ref{thm:verification-mfg} applies to MFGs with measurable coefficients and, in particular, can accommodate cases in which the frozen-flow value function is discontinuous. We illustrate this feature using the mean field ranking game studied in \cite{ankirchner2024large}.
The game models a tournament among a continuum of homogeneous portfolio managers: each manager controls the volatility of their own gains over a finite horizon, and a fixed bonus is paid to those managers who finish in the best-performing fraction   of the population. Rank-based rewards of this type have also been studied under \emph{drift} control, for finite-player tournaments and in the mean field limit; see \cite{BayraktarZhang2016RankMFG, BayraktarCvitanicZhang2019Tournament, BayraktarZhang2021TerminalRanking}. Here the managers instead control the diffusion coefficient. The discontinuity of these rank-based costs leads to a discontinuous value function for the representative player’s problem. Despite this,   Theorem  \ref{thm:verification-mfg} can be applied   to construct an MFE for the game.

Specifically, fix $T>0$, $0<\sigma_1<\sigma_2$, and a winning fraction $p\in(0,1)$.
Let
\begin{equation} 
\label{eq:example_rank}
 A=[\sigma_1,\sigma_2] , \quad    \rho=\delta_0,   \quad  b=0,
 \quad 
 \sigma(t,x,a,\mu)=a,
 \quad 
 f=0,  
 \quad 
 g(x,\nu)=-\one_{\{x> Q_{1-p}(\nu)\}},
 \end{equation} where $ Q_{1-p}(\nu)$ is the $(1-p)$-quantile of $\nu$ given by
 $$
 Q_{1-p}(\nu)\coloneqq \inf\{z\in\R\mid \nu(({-\infty},z])\ge 1-p\}.
 $$
 Minimizing the terminal cost $g$ is equivalent to maximizing the probability of finishing strictly above the population cutoff $Q_{1-p}(\nu)$.

We now apply Theorem \ref{thm:verification-mfg} to 
verify that the strategy given in  \cite[Theorem 3.5]{ankirchner2024large}
remains an MFE in the present setting with relaxed policies.
To this end, observe that 
since $\sigma$ is bounded and uniformly  bounded away
from zero,  it follows from \cite[Theorem 2.6.1]{krylov1980controlled} and \cite[Exercise 7.3.3]{stroock2007multidimensional} that,  
for  any given  $\gamma\in\mathcal P(A\mid\mathbb T\times\R^d)$,
the controlled    state process
\eqref{eq:closed-sde} has a 
unique weak solution.
We denote by 
$P^\gamma$ the joint state-control law on $\Omega$ induced by the policy $\gamma$. 

 \begin{proposition}
\label{prop:ranking_game}

 Assume \eqref{eq:example_rank}. 
 Define $\gamma^*\in\mathcal P(A\mid\mathbb T\times\R^d)$ by 
 $\gamma^*(\dd a|t,x)=\delta_{a_{K^*}(x)}(\dd a)$, where\footnote{$\Phi$ denotes the cumulative distribution function   of the standard normal distribution. } \begin{equation*}
a_{K^*}(x)
\coloneqq \begin{cases}
 \sigma_1,
     &x\ge K^*,
     \\
      \sigma_2, 
     &x< K^*,
     \end{cases}
 \quad 
 K^*\coloneqq \begin{cases}
 -\sigma_2\sqrt T\,
 \Phi^{-1}\left(\dfrac{p(\sigma_1+\sigma_2)}{2\sigma_2}\right),
     &p\le\dfrac{\sigma_2}{\sigma_1+\sigma_2},\\
     \sigma_1\sqrt T\,
 \Phi^{-1}\left(\dfrac{(1-p)(\sigma_1+\sigma_2)}{2\sigma_1}\right),
     &p>\dfrac{\sigma_2}{\sigma_1+\sigma_2}.
 \end{cases}
\end{equation*}
Define $\bmu^*\in \Flow$ by $\mu^*_t=\mathcal L^{P^{\gamma^*}}(X_t)$ for all $t\in \mathbb T$, and $\psi^*\in \mathcal D_\rho^{\bmu^*}$ by 
\begin{equation*}
\psi^*(t,x)\coloneqq \begin{cases}
- \dfrac{2\sigma_2}{\sigma_1+\sigma_2}
 \Phi \left(\dfrac{x-K^*}{\sigma_2\sqrt{T-t}}\right), &t<T, x\le K^*,\\ 
 \dfrac{2\sigma_1}{\sigma_1+\sigma_2}
 \Phi \left(\dfrac{K^*-x}{\sigma_1\sqrt{T-t}}\right)-1,&t<T, x>K^*,
 \\
 -\one_{\{x> K^*\}}, & t=T.
 \end{cases}
 \end{equation*}
 Then $(\bmu^*,P^{\gamma^*}, \psi^*)$ satisfies the conditions in Theorem \ref{thm:verification-mfg}. Consequently, $\bmu^*$ is an equilibrium flow, and $\gamma^*$ is an equilibrium policy. 
 \end{proposition}

Note that the dual variable $\psi^*$ in Proposition \ref{prop:ranking_game} is discontinuous at the point $(T,K^*)$. 
Moreover, $\psi^*$ is the value function of the representative player's problem for the given mean field flow $\bmu^*$.  
Thus, Proposition \ref{prop:ranking_game} demonstrates the applicability of 
Theorem \ref{thm:verification-mfg}  even when the value function is discontinuous. 

\section{Characterization of all MFEs via viscosity solution}
\label{sec:strong_duality}

Theorem~\ref{thm:verification-mfg} provides a sufficient condition for a given triple $(\bmu^*,P^{\gamma^*},\psi^*)$ to induce an MFE. In this section, we show that, under suitable continuity and viscosity comparison assumptions, the conditions in Theorem~\ref{thm:verification-mfg} are also necessary for every MFE, and that the dual variable $\psi^*$ can be chosen as the viscosity solution of the HJB equation associated with the mean field flow $\bmu^*$.

We establish this necessary condition by proving strong duality between problems~\eqref{eq:primal_problem} and~\eqref{eq:dual_max}.
A crucial step is to show   the dual supremum is attained by the viscosity solution, which  is achieved by  extending the stochastic Perron method of~\cite{BayraktarSirbu2012,BayraktarSirbu2013} to the present setting with   controlled martingale laws.

\subsection{Regularity conditions for strong duality
via   viscosity solutions}

We start by introducing the regularity assumptions for the stochastic Perron argument. For a given flow $\bmu\in\Flow$, we recall the definitions of viscosity sub- and supersolutions to the associated HJB equation:
\begin{equation}\label{eq:HJB}
\partial_t u(t,x)+\inf_{a\in A}\left(\mathcal L^{\bmu,a}u(t,x)+f(t,x,a,\mu_t)\right)=0,\qquad u(T,x)=g(x,\mu_T),
\end{equation}
where $\mathcal L^{\bmu,a}$ is defined in~\eqref{eq:generator}. We denote by $\USC_b(\mathbb T\times\R^d)$ and $\LSC_b(\mathbb T\times\R^d)$ the spaces of bounded upper and lower semicontinuous functions, respectively.

\begin{definition}
A function $v:\mathbb T\times\R^d\to\R$ is called a bounded viscosity subsolution (resp.~supersolution) of the differential equation in~\eqref{eq:HJB} if $v\in\USC_b(\mathbb T\times\R^d)$ (resp.~$v\in\LSC_b(\mathbb T\times\R^d)$) and, for every $(t_0,x_0)\in[0,T)\times\R^d$ and $\phi\in C^{1,2}(\mathbb T\times\R^d)$ such that $\phi-v$ attains a local minimum (resp.~maximum) at $(t_0,x_0)$,
\[
\partial_t\phi(t_0,x_0)+\inf_{a\in A}\left(\mathcal L^{\bmu,a}\phi(t_0,x_0)+f(t_0,x_0,a,\mu_{t_0})\right)\ge 0\qquad \textnormal{(resp.~$\le 0$)}.
\]
If $v$ is both a viscosity subsolution and a viscosity supersolution and satisfies the terminal condition, then $v$ is called a viscosity solution of~\eqref{eq:HJB}.
\end{definition}

We strengthen Assumption~\ref{ass:measurable} by imposing the following regularity
condition on the coefficients. 

\begin{assumption}
\label{ass:perron}
It holds for all $\bmu\in \Flow$ that,
\begin{enumerate}[label=\textup{(\roman*)},leftmargin=*]
    \item 
    \label{item:continuous_data}

  The function
$\mathbb T\times\R^d\times A\ni(t,x,a)
\mapsto F(t,x,a)\coloneqq
(b(t,x,a,\mu_t),\sigma(t,x,a,\mu_t),f(t,x,a,\mu_t))
\in\R^d\times\R^{d\times d}\times\R$
is bounded,
 and the family $\{F(\cdot,\cdot,a) \mid a\in A\}$ is locally equicontinuous
on $\mathbb T\times\R^d$.
 The function 
    $ \R^d \ni x\mapsto g(x, \mu_T)\in \R$ is bounded and 
continuous.  
\item 
\label{item:comparison}
The viscosity comparison principle holds for  \eqref{eq:HJB}, namely, if   a  bounded viscosity subsolution $v$ and  a bounded viscosity supersolution $w$ of \eqref{eq:HJB} satisfy $v(T,\cdot)\le w(T,\cdot)$, 
then $v\le w$ on $\mathbb T\times \R^d$. 
\end{enumerate}

\end{assumption}
\begin{remark}\label{rmk:continuity+comparison}
Under Assumption~\ref{ass:perron}\ref{item:continuous_data}, the SDE~\eqref{eq:closed-sde} controlled by any constant action admits a weak solution from any deterministic starting time and any initial distribution~\cite[Example~1.6]{ondrejat2018note}.

Sufficient conditions for   Assumption \ref{ass:perron}\ref{item:comparison}
  have been extensively studied for  possibly degenerate  HJB equations 
  (see e.g, \cite{crandall1992user,diehl2014regularity}).
  For instance, Assumption \ref{ass:perron}\ref{item:comparison} holds    
if  $x\mapsto (b(t,x,a,\mu_t),\sigma(t,x,a,\mu_t))$
is  Lipschitz continuous uniformly in $(t,a)$
(see \cite[Remark 2]{diehl2014regularity}), 
or   if they satisfy a suitable one-sided monotonicity condition  (see e.g., \cite[Example 3.6]{crandall1992user}). 

\end{remark}

\subsection{Stochastic Perron classes}
\label{sec:perron_class_viscosity}

  To define the stochastic Perron classes, we extend  the controlled martingale laws in Section  \ref{sec:primal_formulation} to a dynamic version starting from arbitrary times and initial distributions. Fix $a_0\in A$. For $s\in\mathbb T$ and $\lambda\in\mathcal P(\R^d)$, let $\mathcal P_{s,\lambda}^{\bmu}$ be the set of probability laws $P$ on $\Omega$ such that $\mathcal L^P(X_s)=\lambda$, $X_r=X_s$ for $0\le r\le s$, $\Lambda(dr,da)=\delta_{a_0}(da)dr$ on $[0,s)\times A$, $P$-a.s., and, for every $\varphi\in C_b^{1,2}(\mathbb T\times\R^d)$, the process
\begin{equation}\label{eq:dynamic_martingale_problem}
M_t^\varphi\coloneqq\varphi(t,X_t)-\varphi(s,X_s)-\int_{[s,t]\times A}\left(\partial_r\varphi(r,X_r)+\mathcal L^{\bmu,a}\varphi(r,X_r)\right)\Lambda(dr,da),\qquad s\le t\le T,
\end{equation}
is a $(P,\mathbb F^0)$-martingale. We write $\mathcal P_{s,x}^{\bmu}$ for $\mathcal P_{s,\delta_x}^{\bmu}$. In particular, $\mathcal P_{0,\rho}^{\bmu}=\mathcal P_\rho^{\bmu}$ is the admissible class in the primal problem~\eqref{eq:primal_problem}.
We denote by   $\mathcal T_{s,T}$  the canonical stopping times taking values in $[s,T]$. For any  $P, Q\in \mathcal P( \Omega)$, and $\tau\in \mathcal T_{s,T}$, write $Q\equiv_\tau P$ if $Q$ and $P$ agree on $\mathcal F_\tau^0$, namely,  the two laws have the same distribution of the state and control history up to $\tau$.

We introduce the lower and upper stochastic Perron classes as follows. 
\begin{definition}
Fix $\bmu\in\Flow$. The lower stochastic Perron class $\Sminus^{\bmu}$ consists of $w\in C_b(\mathbb T\times\R^d)$ satisfying $w(T,\cdot)\le g(\cdot,\mu_T)$ and
\begin{equation}\label{eq:perron_lower}
w(\tau,X_\tau)\le \E^P\left[C_{\tau,\theta}^{\bmu}+w(\theta,X_\theta)\,\middle|\,\mathcal F_\tau^P\right],\qquad P\text{-a.s.},
\end{equation}
for every $s\in\mathbb T$, $\lambda\in\mathcal P(\R^d)$, $P\in\mathcal P_{s,\lambda}^{\bmu}$, and $\tau,\theta\in\mathcal T_{s,T}$ with $\tau\le\theta$.

The upper stochastic Perron class $\Splus^{\bmu}$ consists of $w\in C_b(\mathbb T\times\R^d)$ satisfying $w(T,\cdot)\ge g(\cdot,\mu_T)$ and the following continuation property: For every $s\in\mathbb T$, $\lambda\in\mathcal P(\R^d)$, $P\in\mathcal P_{s,\lambda}^{\bmu}$, and $\tau\in\mathcal T_{s,T}$, there exists $Q\in\mathcal P_{s,\lambda}^{\bmu}$ with $Q\equiv_\tau P$ such that, for every $\theta\in\mathcal T_{s,T}$ with $\theta\ge\tau$,
\begin{equation}\label{eq:upper}
w(\tau,X_\tau)\ge \E^Q\left[C_{\tau,\theta}^{\bmu}+w(\theta,X_\theta)\,\middle|\,\mathcal F_\tau^Q\right],\qquad Q\text{-a.s.}
\end{equation}
\end{definition}

Note that $\Sminus^{\bmu}\subseteq\D_\rho^{\bmu}$ by taking $s=0$ and $\lambda=\rho$ in~\eqref{eq:perron_lower}. 
We will show the supremum of the dual problem~\eqref{eq:dual_max} is attained by a function in $\Sminus^{\bmu}$,
with the help of $\Splus^{\bmu}$.
The lower Perron class 
$\Sminus^{\bmu}$
extends the class of smooth subsolutions of the HJB equation~\eqref{eq:HJB} by removing the differentiability requirement; see   Lemma~\ref{lem:perron_class}. This extension is essential for analyzing MFGs with degenerate diffusion coefficients,
since for such games, the dual problem~\eqref{eq:dual_max} may not admit a maximizer  in $\Sminus^{\bmu}\cap C_b^{1,2}(\mathbb T\times\R^d)$, as illustrated in Section~\ref{sec:degenerate_example}.

To connect the Perron classes with the viscosity solution,
we define the following stochastic Perron envelopes such that for all   $(t,x)\in\mathbb T\times\R^d$,
\begin{equation}\label{eq:perron_envelopes}
v^-(t,x)\coloneqq\sup_{w\in\Sminus^{\bmu}}w(t,x),\qquad
v^+(t,x)\coloneqq\inf_{w\in\Splus^{\bmu}}w(t,x),
\end{equation}
The following theorem shows that these envelopes coincide and characterize the unique viscosity solution of the HJB equation~\eqref{eq:HJB}. The key step is to establish their corresponding viscosity super- and subsolution properties, given in Proposition~\ref{prop:envelop_viscosity}.

\begin{theorem}\label{thm:dual_attainment}
Suppose Assumption~\ref{ass:perron} holds and $\bmu\in\Flow$. Then $v^-$ and $v^+$ coincide. This common function, denoted by $v^{\bmu}$, is the unique viscosity solution to the HJB equation 
\eqref{eq:HJB}, and belongs to $\Sminus^{\bmu}$. 
\end{theorem}

\begin{remark}
\label{rmk:value_function_perron}
As a byproduct, Theorem~\ref{thm:dual_attainment} identifies the unique viscosity solution of \eqref{eq:HJB} with the value function of the fixed-flow stochastic control problem, without invoking the dynamic programming principle. Indeed, define the value function $V^{\bmu}:\mathbb T\times \R^d \to \R$ by 
\begin{equation}
\label{eq:value_function}
V^{\bmu}(s,x)=\inf_{P\in\mathcal P_{s,x}^{\bmu}}\E^P\left[C_{s,T}^{\bmu}+g(X_T,\mu_T)\right].
\end{equation}
For every $\ell\in\Sminus^{\bmu}$, the lower Perron property implies that
$\ell(s,x)\le V^{\bmu}(s,x)$. On the other hand, for every
$w\in\Splus^{\bmu}$, the upper Perron property at time $s$
provides $Q\in\mathcal P_{s,x}^{\bmu}$ such that
\[
w(s,x)\ge \E^Q\left[C_{s,T}^{\bmu}+g(X_T,\mu_T)\right]
\ge V^{\bmu}(s,x).
\]
Consequently, $v^-\le V^{\bmu}\le v^+$, and Theorem~\ref{thm:dual_attainment}
implies $V^{\bmu}=v^{\bmu}$.

\end{remark}

\subsection{Necessary conditions for MFEs}
\label{sec:necessary}

Based on Theorem~\ref{thm:dual_attainment}, we now establish strong duality between the primal problem~\eqref{eq:primal_problem} and the dual problem~\eqref{eq:dual_max}, together with attainment of the dual supremum. For each $\bmu\in\Flow$, let $v^{\bmu}$ denote the viscosity solution obtained in Theorem~\ref{thm:dual_attainment}.

\begin{proposition}\label{prop:dual_attainment}
Suppose Assumption~\ref{ass:perron} holds and $\bmu\in\Flow$. Then
\[
\inf_{P\in\Pcal_\rho^{\bmu}}J^{\bmu}(P)
=\sup_{\psi\in\D_\rho^{\bmu}}D_\rho(\psi)
=D_\rho(v^{\bmu}).
\]
In particular, the dual supremum is attained at $v^{\bmu}\in\Sminus^{\bmu}$.
\end{proposition}

Using the dual attainment in Proposition~\ref{prop:dual_attainment}, we establish the converse of Theorem~\ref{thm:verification-mfg}: any MFE must satisfy the primal-dual conditions stated therein.

\begin{theorem}\label{thm:necessary_condition}
Suppose Assumption~\ref{ass:perron} holds. If $(X^*,\gamma^*,\bmu^*)$ is an MFE, then there exist $P^*\in\Pcal_\rho^{\bmu^*}$ and $\psi^*\in\D_\rho^{\bmu^*}$ such that the triple $(\bmu^*,P^*,\psi^*)$ satisfies Conditions~\ref{item:complementarity} and~\ref{item:consistency_P_mu} in Theorem~\ref{thm:verification-mfg}. In particular, one can choose $P^*$ as the law of $(X^*,\Lambda^*)$ on $\Omega$, where $\Lambda^*(dt,da)\coloneqq\gamma^*(da\mid t,X_t^*)\,dt$, and $\psi^*=v^{\bmu^*}\in\Sminus^{\bmu^*}$.
\end{theorem}

Indeed, the optimality of $(X^*,\gamma^*)$ given $\bmu^*$ and Proposition~\ref{prop:primal_equivalence} imply that $\inf_{P\in\Pcal_\rho^{\bmu^*}}J^{\bmu^*}(P)=J^{\bmu^*}(P^*)$. This  along with Proposition~\ref{prop:dual_attainment}  yields $J^{\bmu^*}(P^*)=D_\rho(v^{\bmu^*})$. Proposition~\ref{prop:stochastic-verification} then gives the complementarity condition with $\psi^*=v^{\bmu^*}$. The consistency condition follows from that of the MFE.

Theorems~\ref{thm:verification-mfg} and~\ref{thm:necessary_condition} completely characterize the set of all MFEs under Assumption~\ref{ass:perron}. This result applies to MFGs in which both the drift and diffusion coefficients are controlled and the diffusion can be degenerate.

Compared with the primal-dual characterization in~\cite{GuoHuZhangZhang2025}, Theorem~\ref{thm:necessary_condition} removes the smoothness requirement on the dual variable to accommodate the possibly nondifferentiable value function $v^{\bmu^*}$. Indeed, \cite{GuoHuZhangZhang2025} characterizes the set of MFEs using smooth subsolutions of the frozen-flow HJB equation, as in~\eqref{eq:smooth_sub}, and establishes dual attainment via the Evans--Krylov theory under additional regularity and nondegeneracy assumptions (see~\cite[Proposition 5.4]{GuoHuZhangZhang2025}).

\subsection{Example: MFGs with degenerate diffusions}
\label{sec:degenerate_example}

We consider an MFG in which the representative player controls the volatility of a scaled Brownian motion to meet a population-dependent terminal target. We construct an equilibrium for which the value function has a kink and attains the stochastic dual maximum. What rules out a different, smooth optimizer is that every continuous optimizer must agree with the value function at time zero on an interval containing the kink. This is a statement about attainment; it does not determine the supremum over smooth feasible functions.

Specifically, fix $T>0$ and $\overline{\sigma}>0$. Let
\begin{equation}\label{eq:example_degenerate_1}
A=[0,\overline{\sigma}],\qquad \rho=\textrm{Unif}[-1,1],\qquad b=0,\qquad \sigma(t,x,a,\mu)=a,\qquad f=0.
\end{equation}
Let $h\in C_b(\R)$ be odd, and define
\begin{equation}\label{eq:example_degenerate_2}
g(x,\nu)\coloneqq |x-k(\nu)|\wedge 1,\qquad k(\nu)\coloneqq\int_{\R}h(y)\,\nu(\dd y).
\end{equation}
Minimizing the terminal cost $g$ indicates that the player aims to stay close to the population-dependent target $k(\nu)$. For $\tau\ge 0$ and $r\in\R$, define
\begin{equation}\label{eq:H}
\ell(r)\coloneqq(-1)\vee(r\wedge 1),\qquad H(\tau,r)\coloneqq\E\bigl[\ell(r+\overline{\sigma}\sqrt{\tau}\,Z)\bigr],\qquad Z\sim N(0,1).
\end{equation}

\begin{proposition}\label{prop:example_degenrate}
Assume~\eqref{eq:example_degenerate_1} and~\eqref{eq:example_degenerate_2}. Then Assumption~\ref{ass:perron} holds, and Theorems~\ref{thm:verification-mfg} and~\ref{thm:necessary_condition} provide necessary and sufficient conditions for an MFE.

Let $X_0\sim\rho$ be independent of a Brownian motion $W$. Define $\eta\coloneqq\inf\{t\ge 0\mid X_0+\overline{\sigma}W_t=0\}$, and set $X_t^*\coloneqq X_0+\overline{\sigma}W_{t\wedge\eta}$ for $t\in\mathbb T$ and $\Lambda^*(\dd t,\dd a)\coloneqq\dd t\,\delta_{\overline{\sigma}\one_{\{t<\eta\}}}(\dd a)$. Let $P^*$ be the law of $(X^*,\Lambda^*)$ on $\Omega$, and define, for all $(t,x)\in\mathbb T\times\R$,
\begin{equation}\label{eq:candidate}
\mu_t^*\coloneqq\mathcal L^{P^*}(X_t),\qquad \gamma^*(\dd a\mid t,x)\coloneqq\delta_{\overline{\sigma}\one_{\{x\ne 0\}}}(\dd a),\qquad \psi^*(t,x)\coloneqq H(T-t,|x|).
\end{equation}
Then the following statements hold.
\begin{enumerate}[label=\textup{(\roman*)},leftmargin=*]
\item\label{item:nash_example} The triple $(X^*,\gamma^*,\bmu^*)$ is an MFE, and $v^{\bmu^*}=\psi^*$. In particular, $\psi^*(T,x)=g(x,\mu_T^*)$ for all $x\in\R$, and for all $\tau,\theta\in\mathcal T_{0,T}$ with $\tau\le\theta$,
\[
\psi^*(\tau,X_\tau)=\E^{P^*}\left[\psi^*(\theta,X_\theta)\,\middle|\,\F_\tau^{P^*}\right],\qquad P^*\text{-a.s.}
\]
\item\label{item:value_example} The function $\psi^*$ is the unique bounded continuous viscosity solution of the HJB equation~\eqref{eq:HJB} associated with $\bmu^*$. For every $t\in\mathbb T$, $\psi^*(t,\cdot)$ is Lipschitz continuous but is not differentiable at $x=0$.
\item\label{item:attainment_example} The function $\psi^*\in\Sminus^{\bmu^*}$ attains the maximum in~\eqref{eq:dual_max}. Every maximizer $w\in\D_\rho^{\bmu^*}$ for which $w(0,\cdot)$ is continuous satisfies $w(0,x)=\psi^*(0,x)$ for all $x\in[-1,1]$. In particular, no function in $\D_\rho^{\bmu^*}\cap C_b^{1,2}(\mathbb T\times\R)$ attains this maximum.
\end{enumerate}
\end{proposition}

Theorem~\ref{thm:necessary_condition} applies even when the controlled state process is not unique in law. Indeed, in Proposition~\ref{prop:example_degenrate}, the controlled SDE under the policy $\gamma^*$,
\[
\dd X_t=\overline{\sigma}\one_{\{X_t\ne 0\}}\,\dd W_t,
\]
has multiple weak solutions. After the process reaches $0$, both remaining at $0$ and continuing as a Brownian motion with volatility $\overline{\sigma}$ yield weak solutions. The equilibrium specification therefore includes the particular law of the controlled state process.

\section{Discussion: Dual functions beyond the value function}
\label{appendix:subsolution_dual}

Section~\ref{sec:strong_duality} shows that, under suitable regularity conditions, the value
function of the representative player's control problem attains the dual
optimum and  characterizes all equilibria in an MFG.
However, we emphasize that it is still beneficial to consider dual
functions beyond the value function when solving an MFG. This approach not only simplifies the proofs of the verification theorems,
as noted in Remark~\ref{rmk:martingale_condition}, but also unifies existing nonsmooth verification
results in the literature and offers additional flexibility when the value
function is difficult to compute.

In this section, we illustrate these advantages using a single-agent
control problem, but similar arguments extend naturally to MFGs. Specifically, we show in Section~\ref{sec:viscosity_subsolution_dual}
that a suitable \emph{viscosity subsolution} of the HJB
equation~\eqref{eq:HJB} can serve as the dual function in
Proposition~\ref{prop:stochastic-verification}, recovering
\cite[Theorem~4.1]{gozzi2005corrected} as a special case. Moreover, in
Section~\ref{sec:tracking_projected_dual}, we solve a family of multidimensional stochastic tracking problems using
a common lower-dimensional dual function. This function can be computed
by solving a single one-dimensional PDE and differs from the value
function of each control problem  almost everywhere.
For notational simplicity, we omit the superscript $\bmu$.

\subsection{Viscosity subsolution   as     dual function}
\label{sec:viscosity_subsolution_dual}

The viscosity subsolutions used in the verification theorems of \cite{zhou1997stochastic,gozzi2005corrected,gozzi2010erratum} are feasible for the stochastic dual, and the additional conditions along the candidate control give equality in the dual bound. Consequently, Proposition~\ref{prop:stochastic-verification} recovers their verification results as special cases and extends the analysis beyond continuous viscosity subsolutions.

We assume for simplicity that the coefficients are Lipschitz continuous, as in \cite{zhou1997stochastic,gozzi2005corrected,gozzi2010erratum}. The same results hold if the coefficients are equicontinuous and the parabolic HJB equation \eqref{eq:HJB} satisfies the comparison principle 
as in Assumption \ref{ass:perron}
on every   finite time interval.

\begin{assumption}
\label{assum:lipschitz}
   $A$ is a compact metric space. 
    Each function $\varphi\in \{b,\sigma,f\}$ is bounded  and jointly continuous in $(t,x,a)$, and   Lipschitz continuous in $x\in \R^d$, uniformly in $(t,a) \in \mathbb T\times A$.  
The function $g$ is bounded and Lipschitz continuous. 

\end{assumption}

 First,  under
Assumption \ref{assum:lipschitz},
any continuous viscosity subsolution
of the HJB equation 
\eqref{eq:HJB} is an admissible   dual function given in 
Definition~\ref{def:stochastic_duality}.

 \begin{proposition}
 \label{prop:vis_subsolution_dual}
    Suppose  Assumption \ref{assum:lipschitz} holds. Then every viscosity subsolution  
      $u\in C_b(\mathbb T\times\R^d)$  of \eqref{eq:HJB} satisfying  $u(T,\cdot)\le g$   belongs to $\D_\rho$.

 \end{proposition}

To state the  verification  result,
let $\mathbb S^d$ be the space of symmetric $d\times d$-matrices,
and 
let $H:\mathbb T\times \R^d\times \R^d\times \mathbb S^d\times A\to \R$ be such that 
\begin{equation}
    H(t,x,p,M,a)\coloneqq
    b(t,x,a)^{\mathsf T} p
+
\frac12\Tr\left(
[\sigma\sigma^{\mathsf T}](t,x,a)M
\right)+f(t,x,a).
\end{equation}
Given a function $U:\mathbb T\times \R^d\to \R$, for all $(t_0,x_0)\in (0,T)\times \R^d$,
we define the parabolic superjet $\jet U(t_0,x_0)$ to be the collection of $(\alpha,p,M)\in \R\times \R^d\times \mathbb S^d$ such that
for all $h\ge 0$ and $z\in \R^d$,
\begin{equation}
 U(t_0+h,x_0+z)\le U(t_0,x_0)+\alpha h+p^{\mathsf T} z
                 +\tfrac12z^{\mathsf T} Mz+o(h+|z|^2),\quad \textnormal{as   $(h,z)\to(0,0)$}.
 \label{eq:jet}
\end{equation}
 For the sake of exposition, we   provide a verification result for optimal strict controls  as in \cite{gozzi2005corrected,gozzi2010erratum}.
   
\begin{theorem} 
\label{thm:viscosity_verification}
Suppose Assumption \ref{assum:lipschitz} holds. Fix $x_0\in\R^d$ and let
$\rho=\delta_{x_0}$.  Let $U\in C_b(\mathbb T\times\R^d)$ be a viscosity subsolution of \eqref{eq:HJB} with $U(T,\cdot)=g$. Suppose that there exist constants  $ C_0,m\ge0$
such that  
\begin{equation}
\label{eq:viscosity_regularity}
\begin{aligned}
 U(t+h,x)-U(t,x)&\le C_0(1+|x|^m)h,
       &&
       \textnormal{for all $x\in \R^d$, $0<t<t+h\le T$},
       \\
 U(t,\cdot)-C_0|\cdot|^2&\text{ is concave on }\R^d,
       && \textnormal{for all $0<t\le T$ }.
\end{aligned}
\end{equation}
 Let $(\tilde\Omega, \mathcal F,
 \mathbb P)$ be a standard probability space supporting a $d$-dimensional Brownian motion $W$ with     augmented natural filtration $\mathbb F=(\mathcal F_t)_{t\in \mathbb T}$. Let  $a^*$ be an $\mathbb F$-progressively measurable, $A$-valued  process, and  $X^*$ be the strong solution to  the following dynamics
\begin{equation*}
 dX_t=b(t,X_t,a_t^*)\dd t+\sigma(t,X_t,a_t^*)\dd W_t,
 \qquad X_0=x_0\in \R^d.
\end{equation*}
Suppose that there exist  $\mathbb F$-progressively measurable, square-integrable $\R\times \R^d\times \mathbb S^d$-valued   processes $(\alpha,p,M)$  such that 
\begin{equation}
\label{eq:viscosity_verification}
\begin{aligned}
 &(\alpha_t,p_t,M_t)\in\jet U(t,X_t^*),
 \quad  \textnormal{for $\dd t\otimes \mathbb P$-almost every $(t,\omega)$,}
 \\
 &\E^{\mathbb P} \left[\int_0^T 
\left(
 \alpha_t + H(t,X_t^*,p_t,M_t,a_t^*)\right)
 \dd t\right]
   \le0. 
\end{aligned}
\end{equation}
Let $P^*$ be the   law of $(X^*,\delta_{a_t^*}(\dd a)\dd t )$ on the canonical space $\Omega$. Then
  $P^*$ and $U$ satisfy the zero-duality-gap condition \eqref{eq:no_duality}  
  in Proposition~\ref{prop:stochastic-verification}. Consequently,  
   $P^*$ and $U$
  are   optimizers  for  \eqref{eq:primal_problem} and  \eqref{eq:dual_max}, respectively.  
 
\end{theorem}

 \subsection{Example: 
   stochastic tracking problems with low-rank noise}
 \label{sec:tracking_projected_dual}

We further illustrate the flexibility of Proposition~\ref{prop:stochastic-verification} using a family of multidimensional stochastic tracking problems with low-rank additive Brownian noise. We use a common lower-dimensional dual function to verify optimality for the entire family. For each problem, the dual function coincides with the value function on the subspace where the noise acts and is strictly smaller elsewhere. Computing the dual function requires solving a single one-dimensional PDE, whereas computing each value function requires solving a multidimensional PDE.

Motivated by \cite{Ikeda1977ACT}, consider the single-player version of problem~\eqref{eq:control_cost} with horizon $T=1$ and
action space $A=\{a\in\mathbb R^d \mid |a|\le 1\}$. Let $E\subset\mathbb R^d$
be a $k$-dimensional subspace, with $1\le k<d$, and let $P_E\in \R^{d\times d}$ denote the
orthogonal projection onto $E$.  For $x_0\in E, \sigma_0>0$, take
\[
    \rho=\delta_{x_0},\quad b(t,x,a)=a, \quad \sigma(t,x,a)=\sigma_0 P_E, \quad
    f \equiv 0, 
\]
and 
$g: \mathbb R^d\to\mathbb R$ is  bounded, 
Borel measurable, and it holds for  a bounded, continuous,  and strictly increasing 
$G:[0,\infty)\to \R$ that  
\begin{equation}
\label{eq:g_tracking}
    g(x)\ge G(|x|) \quad \text{for all }x\in\mathbb R^d,
    \qquad
    g(x)=G(|x|) \quad \text{for all }x\in E .
\end{equation}

In this problem, the controller chooses a drift taking values in $A$  to keep a Brownian motion close to the origin, while the noise acts only along $E$.
We denote by $V:[0,1]\times \R^d\to \R$ the value function given in   \eqref{eq:value_function}:
\begin{equation*}
V (t,x)=\inf_{P\in\mathcal P_{t,x}}\E^P\left[g(X_T)\right],
\end{equation*}
where $ \mathcal P_{s,x}$ is defined in Section \ref{sec:perron_class_viscosity}. 
The following proposition  characterizes the optimal control  using a dual function distinct from the value function.

\begin{proposition}
\label{prop:tracking}
  Define $\alpha^*:\R^d\to A$ by 
  $\alpha^*(x) = -\frac{ P_E x}{|P_E x|}\one_{\{P_E x\ne0\}}$. For $y\in E$, let $\mathbb Q_y$ be the law of the weak solution to 
$\dd Y_s=\alpha^*(Y_s)\,\dd s+\sigma_0\,\dd W_s^E$ with $Y_0=y$, where $W^E$ is an $E$-valued  Brownian
motion.  
Define $\psi:[0,1]\times\R^d \to \R$ by 
\begin{equation} 
\label{eq:psi_tracking}
\psi(t,x)=\E^{\mathbb Q_{P_E x}}\left[G(|Y_{1-t}|)\right].
\end{equation}
Let $X^*$ be the coordinate process on $C([0,1]; E)$ under $\mathbb Q_{x_0}$,
and 
 $P^*$ be the law of $(X^*,\Lambda^*)$ under $\mathbb Q_{x_0}$,
where
$ 
    \Lambda^*(\dd s,\dd a)=\dd s\,\delta_{\alpha^*(X_s^*)}(\dd a). 
$ 
Then   $P^*$ and $\psi$ are
optimizers  for  \eqref{eq:primal_problem} and  \eqref{eq:dual_max}, respectively.  
Moreover, 
$\psi$ coincides with the value function $V$ only on $[0,1]\times E$, i.e., 
for all $t\in[0,1]$,
\begin{equation}
\label{eq:g_V_tracking}
V(t,x)=\psi(t,x),\quad \forall x\in E;\qquad
 V(t,x)>\psi(t,x),\quad \forall x\notin E.              
\end{equation}
\end{proposition}

Observe that the dual function $\psi$ defined in~\eqref{eq:psi_tracking}
depends on the terminal cost $g$ only through its radial lower bound $G$.
Thus, for every
 $g$ satisfying~\eqref{eq:g_tracking}, the same dual function
proves that the   feedback control $\alpha^*$ solves the control problem with the terminal cost $g$   and  initial states in $E$.
As shown in \eqref{eq:g_V_tracking},
$\psi$ agrees with the corresponding value function precisely on
$[0,1]\times E$, a set of Lebesgue measure zero.

Moreover, this common dual function is simpler to compute than the
  value functions. Indeed, by~\eqref{eq:psi_tracking} and
the rotational symmetry of $Y$, we can write
$\psi(t,x)=H(t,|P_E x|^2)$, where $H$ solves the following one-dimensional
linear PDE  (see~\eqref{eq:squared_norm_a*}):
\[
\begin{aligned}
  \partial_t H
  +(k\sigma_0^2-2\sqrt z)\,\partial_z H
  +2\sigma_0^2 z\,\partial_{zz}H &= 0,
      \quad 0\le t<1,  z>0; \quad 
  H(1,z) = G(\sqrt z),
       \quad z\ge0.
\end{aligned}
\]
In contrast, the value function depends on the full terminal cost $g$, which need
not be rotationally symmetric away from $E$. Computing these value
functions   would therefore 
require solving a semilinear PDE on $[0,1]\times\R^d$.

\section{Proofs}\label{sec:proofs}

\subsection{Proof of Proposition~\ref{prop:primal_equivalence}}

\begin{proof}[Proof of Proposition \ref{prop:primal_equivalence}]
Fix a population flow $\bmu$. First, let $(X,\gamma)\in\mathcal A_{\rm M}(\bmu)$ and define the random measure $\Lambda(\dd t,\dd a)\coloneqq\gamma(\dd a|t,X_t)\dd t$. Let $P$ be the law of $(X,\Lambda)$ on the canonical space $\Omega$. By It\^o's formula, $P\in\mathcal P_\rho^{\bmu}$, and directly from the definitions, $J^{\bmu}(P)=J_{\rm M}^{\bmu}(X,\gamma)$. Hence $\inf_{P\in\mathcal P_\rho^{\bmu}}J^{\bmu}(P)\le\inf_{(X,\gamma)\in\mathcal A_{\rm M}(\bmu)}J_{\rm M}^{\bmu}(X,\gamma)$.

Conversely, let $P\in\mathcal P_\rho^{\bmu}$ and set $m_t^P\coloneqq P\circ X_t^{-1}$ for any $t\in\mathbb T$. Define the finite measure $\xi^P$ on $\mathbb T\times\R^d\times A$ by
\[
\int_{\mathbb T\times\R^d\times A}h(t,x,a)\,\xi^P(\dd t,\dd x,\dd a)
\coloneqq\E^P\left[\int_{\mathbb T\times A}h(t,X_t,a)\Lambda(\dd t,\dd a)\right]
\]
for bounded Borel functions $h$. Its $(t,x)$-marginal is $m_t^P(\dd x)\dd t$, and hence there exists a Borel kernel $\gamma(\dd a|t,x)$ such that $\xi^P(\dd t,\dd x,\dd a)=\gamma(\dd a|t,x)m_t^P(\dd x)\dd t$. Applying \eqref{eq:martingale_problem} to $\phi(t,x)=\varphi(x)$, with $\varphi\in C_c^2(\R^d)$, and taking expectations yields, for every $t\in\mathbb T$,
\[
\int_{\R^d}\varphi(x)m_t^P(\dd x)-\int_{\R^d}\varphi(x)\rho(\dd x)
=\int_{[0,t]\times\R^d\times A}\mathcal L^{\bmu,a}\varphi(s,x)\,\xi^P(\dd s,\dd x,\dd a).
\]
Equivalently, $(m_t^P)_{t\in\mathbb T}$ satisfies the weak Fokker--Planck equation associated with the relaxed Markov kernel $\gamma$, namely equation (7.2) of \cite{GuoHuZhangZhang2025}. Moreover, $t\mapsto m_t^P$ is narrowly continuous since $X$ has continuous paths. 
Set $\widetilde\gamma\coloneqq \gamma$.
Applying the superposition argument used in \cite[Proposition 7.3]{GuoHuZhangZhang2025}, there exists $(\widetilde X,\widetilde\gamma)\in\mathcal A_{\rm M}(\bmu)$ such that $\mathcal L(\widetilde X_t)=m_t^P$ for all $t\in\mathbb T$. By the disintegration above, $J_{\rm M}^{\bmu}(\widetilde X,\widetilde\gamma)=J^{\bmu}(P)$. Therefore, $\inf_{(X,\gamma)\in\mathcal A_{\rm M}(\bmu)}J_{\rm M}^{\bmu}(X,\gamma)\le\inf_{P\in\mathcal P_\rho^{\bmu}}J^{\bmu}(P)$. This finishes the proof.
\end{proof}

\subsection{Proofs of Propositions \ref{prop:weak_duality_stochastic}, \ref{prop:stochastic-verification},
and   \ref{prop:ranking_game}}

\begin{proof}[Proof of Proposition \ref{prop:weak_duality_stochastic}]
Fix
$P\in \mathcal P_\rho^{\bmu} $ and 
$\psi\in \D^{\bmu}_\rho$. 
Since $\mathcal L^P(X_0)=\rho$,
$$
D_\rho(\psi)=\mathbb E^P[\psi(0,X_0) ]\le  \mathbb E^P[C_{0,T}^{\bmu}+\psi(T,X_T) ]
\le \mathbb E^P[C_{0,T}^{\bmu}+g(X_T,\mu_T)]=J^{\bmu}(P),
$$
where the first inequality used 
   \eqref{eq:stochastic_dual} (with $\tau=0$ and $\theta=T$),
   and the second inequality used 
   $\psi(T,x)\le g(x,\mu_T)$ for all $x\in \R^d$. This finishes the proof.
\end{proof}

\begin{proof}[Proof of Proposition \ref{prop:stochastic-verification}]
   By Proposition \ref{prop:weak_duality_stochastic},  any feasible pair $(P^*, \psi^*)$ satisfying \eqref{eq:no_duality} is optimal.
   It remains to prove the equivalence between \eqref{eq:no_duality} and 
   \eqref{eq:terminal-contact}-\eqref{eq:martingale-system}.
 For any $P\in \mathcal P_\rho^{\bmu}$ and $\psi\in\D^{\bmu}_\rho$, define the residuals  
\begin{align*}
 R_T(P,\psi)
 &\coloneqq \E^P[g(X_T,\mu_T)-\psi(T,X_T)],\\
 R_M(P,\psi)
 &\coloneqq
 \E^P[\psi(T,X_T)+C^{\bmu}_{0,T}]-D_\rho(\psi).
\end{align*}
Both terms are nonnegative and
\begin{equation}\label{eq:stochastic-gap}
 J^{\bmu}(P)-D_\rho(\psi)=R_T(P,\psi)+R_M(P,\psi).
\end{equation}

Suppose that $P^*\in \mathcal P_\rho^{\bmu} $ and 
$\psi^*\in \D^{\bmu}_\rho$ satisfy  \eqref{eq:no_duality}. Then 
$R_T(P^*,\psi^*)=0$ and $ R_M(P^*,\psi^*)=0$.  This along with  $g(X_T,\mu_T)-\psi^*(T,X_T)\ge 0$ implies \eqref{eq:terminal-contact}.
Now 
 fix 
 stopping times
$\tau,\theta\in \mathcal T_{0,T}$ with 
$\tau\le\theta$,
 and define
 $Y_t\coloneqq \psi^*(t,X_t)+C^{\bmu}_{0,t}$ for all $t\in \mathbb T$.
 The fact that $C^{\bmu}_{0,\theta}=C^{\bmu}_{0,\tau}+C^{\bmu}_{\tau,\theta}$,
 the  $\F_\tau^0$-measurability of $C^{\bmu}_{0,\tau}$, the inequality \eqref{eq:stochastic_dual}, and 
the law of total expectation 
 imply that
\[
\E^{P^*}[Y_0]
\le
\E^{P^*}[Y_\tau]
\le
\E^{P^*}[Y_\theta]
\le
\E^{P^*}[Y_T]
=
\E^{P^*}[Y_0],
\]
where the last equality used $R_M(P^*,\psi^*)=0$.  Thus 
$\E^{P^*}[Y_\theta]=\E^{P^*}[Y_\tau].$  
By \eqref{eq:stochastic_dual},
the  random
variable
$ 
Z_{\tau,\theta}
 \coloneqq 
\E^{P^*}[Y_\theta\mid\F_\tau^{P^*}]-Y_\tau 
$
is nonnegative, 
and 
$ 
\E^{P^*}[Z_{\tau,\theta}]
=
\E^{P^*}[Y_\theta]-\E^{P^*}[Y_\tau]
=
0$.
It follows that $Z_{\tau,\theta}=0$, $P^*$-a.s., and hence
$ 
Y_\tau
=
\E^{P^*}[Y_\theta\mid\F_\tau^{P^*}]$,
$P^*$-a.s. This proves 
\eqref{eq:martingale-system}.

Conversely, suppose that \eqref{eq:terminal-contact} and \eqref{eq:martingale-system} hold. Applying \eqref{eq:martingale-system} with \(\tau=0\) and \(\theta=T\), then taking expectations, yields
\begin{align*}
D_\rho(\psi^*)
&=\E^{P^*}[\psi^*(0,X_0)] =\E^{P^*}\!\left[
C^{\bmu}_{0,T}+\psi^*(T,X_T)
\right] =\E^{P^*} \left[
C^{\bmu}_{0,T}+g(X_T,\mu_T)
\right] =J^{\bmu}(P^*),
\end{align*}
where the third equality uses \eqref{eq:terminal-contact}.
This proves \eqref{eq:no_duality} and completes the proof.
\end{proof}

\begin{proof}[Proof of Proposition \ref{prop:ranking_game}]
    It is clear that  $\bmu^*\in \Flow$ since it  is the marginal flow of the weak solution to \eqref{eq:closed-sde} induced by $\gamma^*$. Moreover, $P^{\gamma^*}\in\mathcal P_\rho^{\bmu^*}$.
    
    To   show $\psi^*\in \D_\rho^{\bmu^*}$ as in Definition \ref{def:stochastic_duality}, observe that $\psi^*$ is Borel measurable and hence universally measurable.
   We now show that $\psi^*$ satisfies  the submartingale condition \eqref{eq:stochastic_dual}. To handle the discontinuity of $\psi^*$,
 for all  $\varepsilon>0$, define $\psi^\varepsilon$ by   the two
pre-terminal branches of $\psi^*$, replacing $T-t$ with
$T+\varepsilon-t$, for every $t\in \mathbb T$.
A direct computation shows that $\psi^\varepsilon\in C_b^{1,2}([0,T]\times\R)$, $-1\le \psi^\varepsilon\le 0$, 
 \begin{equation}
 \label{eq:psi_epsilon_pde}
\partial_t\psi^\varepsilon(t,x)
+\frac{a_{K^*}(x)^2}{2}
 \partial_{xx}\psi^\varepsilon(t,x)=0, \quad \forall (t,x)\in \mathbb T\times \R, 
\end{equation}
and $\partial_{xx}\psi^\varepsilon(t,x)$  is strictly negative when $x<K^*$, vanishes at $x=K^*$, and is strictly positive when $x>K^*$.
Now fix  
$P\in\mathcal P_{\rho}^{\bmu^*}$.
Under $P$,   $X$
is a continuous square-integrable martingale  satisfying $X_0=0$ and for all $t\in [0,T]$, 
$
\dd X_t =c_t \dd W_t$, where   $c$ is an    adapted process taking values in $[\sigma_1,\sigma_2]$. Applying It\^o's formula yields
\begin{align}
\label{eq:ito_psi_epsilon}
  \dd \psi^\varepsilon(t,X_t)=  
\left(\partial_t\psi^\varepsilon(t,X_t)
+\frac{c^2_t}{2}   \partial_{xx}\psi^\varepsilon(t,X_t)\right)\dd t 
+c_t \partial_{x}\psi^\varepsilon(t,X_t)\dd W_t. 
\end{align}
By \eqref{eq:psi_epsilon_pde}, the sign of $\partial_{xx} \psi^\varepsilon$, the definition of $a_{K^*}$, and $c_t^2\in [\sigma^2_1,\sigma^2_2]$, 
\begin{equation}\label{eq:ranking-direct-residual}
\partial_t\psi^\varepsilon(t,X_t)
+\frac{c^2_t}{2}\partial_{xx}\psi^\varepsilon(t,X_t)
=
\frac{c^2_t-a_{K^*}(X_t)^2}{2}
\partial_{xx}\psi^\varepsilon(t,X_t)
\ge0.
\end{equation}
This along with 
\eqref{eq:ito_psi_epsilon} implies that 
for all   $\tau, \theta\in \mathcal T_{0,T}$ with 
$\tau\le\theta\le T$,
\begin{equation}\label{eq:ranking-direct-regularized}
\psi^\varepsilon(\tau,X_\tau)
\le
\E^P\left[
\psi^\varepsilon(\theta,X_\theta)\mid\F_\tau^{P}
\right],
\qquad P\text{-a.s.}
\end{equation}
Observe that for all $(t,x)\in \mathbb T\times \R$, $\lim_{\varepsilon\to 0} \psi^\varepsilon(t,x)=\overline\psi (t,x) $, where 
$\overline\psi (t,x) =\psi^*(t,x)$ for all $t<T$, and 
$ 
\overline\psi(T,x)
=
\psi^*(T,x)
-\frac{\sigma_2}{\sigma_1+\sigma_2}\one_{\{x=K^*\}}.
$ 
Since $(\psi^\varepsilon)_{\varepsilon>0}$ is uniformly bounded by $1$, 
conditional dominated convergence in \eqref{eq:ranking-direct-regularized} gives
\begin{equation}
\label{eq:bar_psi_submartingale}
\overline\psi(\tau,X_\tau)
\le
\E^P\left[
\overline\psi(\theta,X_\theta)\mid\F_\tau^{P}
\right], \qquad P\text{-a.s.}
\end{equation}
Now write 
$ 
\psi^*(t,X_t)=\overline\psi(t,X_t)+R_t,
$ where $
R_t\coloneqq
\frac{\sigma_2}{\sigma_1+\sigma_2}
\one_{\{t=T\}}\one_{\{X_T=K^*\}}.
$
Since $R$ is bounded, adapted, and nondecreasing, it is a submartingale. Adding the submartingale inequality for $R$ to \eqref{eq:bar_psi_submartingale} gives the submartingale property of $\psi^*$:
\begin{equation}\label{eq:ranking-direct-submartingale}
\psi^*(\tau,X_\tau)
\le
\E^P\!\left[
\psi^*(\theta,X_\theta)\mid\F_\tau^{P}
\right],
\qquad P\text{-a.s.}
\end{equation}

Finally,
under 
$P^{\gamma^*}$, the diffusion coefficient of $X$ satisfies   $c_t=a_{K^*}(X_t)$, so an equality holds in \eqref{eq:ranking-direct-residual}, 
\eqref{eq:ranking-direct-regularized} 
and \eqref{eq:bar_psi_submartingale}.
Moreover, under the threshold strategy $a_{K^*}$, $X_T$ has a strictly positive density by \cite[Corollary 2.4]{ankirchner2024large}, and hence the process $R$ vanishes $P^{\gamma^*}$-a.s. Thus 
$\psi^*(\tau,X_\tau)
=
\E^{P^{\gamma^*}} \left[
\psi^*(\theta,X_\theta)\mid\F_\tau^{P^{\gamma^*}}
\right]$ for all   stopping times $\tau, \theta\in \mathcal T_{0,T}$ with $\tau\le\theta$. 
The precise expression for the density of $X_T$ given in \cite[Corollary 2.4]{ankirchner2024large}   further shows that 
$Q_{1-p}(\mu_T^*)=K^*$, which implies that  
$ 
\psi^*(T,x)
=
-\one_{\{x>K^*\}}
=
g(x,\mu_T^*)$ for all $x\in \R$.
This proves  that 
$\psi^*\in \D^{\bmu^*}_\rho$, 
and $(\bmu^*,P^{\gamma^*}, \psi^*)$ satisfies the conditions in Theorem \ref{thm:verification-mfg}.
 \end{proof}

\subsection{Proofs of Theorem~\ref{thm:dual_attainment} and Propositions~\ref{prop:dual_attainment} and~\ref{prop:example_degenrate}}

We first establish two stability results of  admissible martingale laws, which will be used in the stochastic Perron argument.

\begin{lemma}[Fixed-action continuation]\label{lem:random_start_continuation}
Suppose Assumption~\ref{ass:perron}\ref{item:continuous_data} holds and $\bmu\in\Flow$. Then $\mathcal P_{s,\lambda}^{\bmu}$ is nonempty for every $s\in\mathbb T$ and $\lambda\in\mathcal P(\R^d)$. Moreover, for every $P\in\mathcal P_{s,\lambda}^{\bmu}$, $\tau\in\mathcal T_{s,T}$, and fixed action $a\in A$, there exists $R\in\mathcal P_{s,\lambda}^{\bmu}$ such that
$R\equiv_\tau P,$ and $ \Lambda(\dd t,\dd\alpha)=\dd t\,\delta_a(\dd\alpha)$ on $ [\tau,T]\times A$,  $R$\text{-a.s.}
\end{lemma}

\begin{proof}
Fix $P\in\mathcal P_{s,\lambda}^{\bmu}$, $\tau\in\mathcal T_{s,T}$, and $a\in A$. We construct an admissible continuation using the joint distribution $m:=P\circ(\tau,X_\tau)^{-1}$ of the starting time and state.

Write $B(t,x):=b(t,x,a,\mu_t)$ and $\Sigma(t,x):=\sigma(t,x,a,\mu_t)$, and let $\pi_T(r):=(0\vee r)\wedge T$. Consider the following SDE on $\R^{d+1}$:
\begin{equation}\label{eq:clock_sde}
\begin{aligned}
\dd S_u&=\dd u,\\
\dd Y_u&=B(\pi_T(S_u),Y_u)\dd u+\Sigma(\pi_T(S_u),Y_u)\dd W_u,\qquad (S_0,Y_0)\sim m.
\end{aligned}
\end{equation}
Under Assumption~\ref{ass:perron}\ref{item:continuous_data}, the coefficients are bounded and continuous. By~\cite[Example~1.6]{ondrejat2018note}, this SDE admits a weak solution with initial distribution $m$, without requiring any moment condition on $m$, nondegeneracy, or uniqueness in law.

By disintegrating the weak solution with respect to $(S_0,Y_0)$, as in~\cite[Remark~1.5]{ondrejat2018note}, we obtain a Borel probability kernel $(r,x)\mapsto K_{r,x}\in\mathcal P(C(\mathbb T;\R^d))$. Since $S_u=r+u$ under the conditional law given $(S_0,Y_0)=(r,x)$, for $m$-almost every $(r,x)$, the law $K_{r,x}$ satisfies the state martingale problem with initial state $x$, drift $B(\pi_T(r+u),\cdot)$, and diffusion coefficient $\Sigma(\pi_T(r+u),\cdot)$. On an $m$-null set, we may define $K_{r,x}$ to be the Dirac measure at the constant path $x$, so that $K_{r,x}(Y_0=x)=1$ for every $(r,x)$.

The kernel $\omega\mapsto K_{\tau(\omega),X_\tau(\omega)}$ is $\mathcal F_\tau^0$-measurable. Define a probability measure on $\Omega\times C(\mathbb T;\R^d)$ by
\[
\Pi(\dd\omega,\dd y):=P(\dd\omega)K_{\tau(\omega),X_\tau(\omega)}(\dd y).
\]
For $(\omega,y)$, write $r=\tau(\omega)$ and define
\begin{equation}\label{eq:fixed_action_reconstruction}
\widetilde X_t:=
\begin{cases}
X_t(\omega),&t\le r,\\
y_{t-r},&t>r,
\end{cases}
\qquad
\widetilde\Lambda(\dd t,\dd\alpha)
:=\mathbf 1_{[0,r]}(t)\Lambda(\omega;\dd t,\dd\alpha)
+\mathbf 1_{(r,T]}(t)\dd t\,\delta_a(\dd\alpha).
\end{equation}
Since $y_0=X_r(\omega)$ holds $\Pi$-almost surely, $\widetilde X$ has continuous paths. The reconstruction is Borel measurable and preserves the state and control history up to $r$. Moreover, since $\tau$ is a canonical stopping time, Galmarino's test gives $\tau(\widetilde X,\widetilde\Lambda)=r$.

Let $R$ be the law of $(\widetilde X,\widetilde\Lambda)$ under $\Pi$. By construction, $R\equiv_\tau P$, and the control equals $a$ after $\tau$, $R$-almost surely. It remains to verify that $R\in\mathcal P_{s,\lambda}^{\bmu}$.

The prescribed initial distribution and the state and control history before $s$ are preserved. Thus it suffices to verify the martingale property. Fix $\varphi\in C_b^{1,2}(\mathbb T\times\R^d)$, and let $M^\varphi$ be the process in the dynamic controlled martingale problem. For deterministic times $s\le u\le v\le T$ and a bounded $\mathcal F_u^0$-measurable random variable $H$, write
\[
M_v^\varphi-M_u^\varphi
=(M_{v\wedge\tau}^\varphi-M_{u\wedge\tau}^\varphi)
+(M_v^\varphi-M_{v\wedge\tau}^\varphi)
-(M_u^\varphi-M_{u\wedge\tau}^\varphi).
\]
The random variable $H(M_{v\wedge\tau}^\varphi-M_{u\wedge\tau}^\varphi)$ is $\mathcal F_\tau^0$-measurable: it vanishes on $\{\tau\le u\}$, while on $\{\tau>u\}$, $H$ is measurable with respect to the stopped history. Since $R\equiv_\tau P$, its expectation under $R$ equals that under $P$. By optional sampling for the bounded $(P,\mathbb F^0)$-martingale $M^\varphi$,
\[
\E^R[H(M_{v\wedge\tau}^\varphi-M_{u\wedge\tau}^\varphi)]
=\E^P[H(M_{v\wedge\tau}^\varphi-M_{u\wedge\tau}^\varphi)]=0.
\]
For the increments after $\tau$, condition on the incoming history $\omega$. The starting time $r=\tau(\omega)$ and state $X_r(\omega)$ are then fixed, and the continuation has law $K_{r,X_r(\omega)}$. Since the reconstructed history up to time $u$ depends on the continuation path only up to elapsed time $(u-r)^+$, the martingale property under $K_{r,X_r(\omega)}$ yields
\[
\E^R\left[H\left((M_v^\varphi-M_{v\wedge\tau}^\varphi)-(M_u^\varphi-M_{u\wedge\tau}^\varphi)\right)\right]=0.
\]
Combining these identities gives $\E^R[H(M_v^\varphi-M_u^\varphi)]=0$. Since $u,v,H$, and $\varphi$ were arbitrary, $M^\varphi$ is an $(R,\mathbb F^0)$-martingale. Therefore $R\in\mathcal P_{s,\lambda}^{\bmu}$, proving the continuation property.

Finally, nonemptiness of $\mathcal P_{s,\lambda}^{\bmu}$ follows from the same weak-existence construction with initial distribution $m=\delta_s\otimes\lambda$, using action $a$ after time $s$ and adjoining the constant state and reference control $a_0$ before $s$.
\end{proof}

\begin{lemma}[Finite pasting of continuation laws]\label{lem:finite_pasting}
Fix $\bmu\in\Flow$, $s\in\mathbb T$, $\lambda\in\mathcal P(\R^d)$, $P\in\mathcal P_{s,\lambda}^{\bmu}$, and $\tau\in\mathcal T_{s,T}$. Suppose $Q_i\in\mathcal P_{s,\lambda}^{\bmu}$ and $Q_i\equiv_\tau P$ for $i=1,\ldots,N$. For an $\mathcal F_\tau^0$-measurable partition $(A_i)_{i=1}^N$ of $\Omega$, define
$Q(B)\coloneqq\sum_{i=1}^N Q_i(B\cap A_i)$ for all  $B\in\mathcal F_T^0$.
Then $Q\in\mathcal P_{s,\lambda}^{\bmu}$ and $Q\equiv_\tau P$.
\end{lemma}

\begin{proof}
Since $A_i\in\mathcal F_\tau^0$ and $Q_i\equiv_\tau P$ for every $i$, for any $B\in\mathcal F_\tau^0$,
\[
Q(B)=\sum_{i=1}^NQ_i(B\cap A_i)=\sum_{i=1}^NP(B\cap A_i)=P(B).
\]
Taking $B=\Omega$ shows that $Q$ is a probability measure. Moreover, $Q\equiv_\tau P$, so $Q$ preserves the prescribed initial distribution and the state and control history before $s$.

It remains to verify the martingale property. Fix $\varphi\in C_b^{1,2}(\mathbb T\times\R^d)$, deterministic times $s\le u\le v\le T$, and a bounded $\mathcal F_u^0$-measurable random variable $H$. Write $M^\varphi$ for the process in the dynamic controlled martingale problem. Decompose its increment as
\[
M_v^\varphi-M_u^\varphi
=(M_{v\wedge\tau}^\varphi-M_{u\wedge\tau}^\varphi)
+(M_v^\varphi-M_{v\wedge\tau}^\varphi)
-(M_u^\varphi-M_{u\wedge\tau}^\varphi).
\]
The random variable $H(M_{v\wedge\tau}^\varphi-M_{u\wedge\tau}^\varphi)$ is $\mathcal F_\tau^0$-measurable. Since $Q\equiv_\tau P$, optional sampling under $P$ gives
\[
\E^Q[H(M_{v\wedge\tau}^\varphi-M_{u\wedge\tau}^\varphi)]
=\E^P[H(M_{v\wedge\tau}^\varphi-M_{u\wedge\tau}^\varphi)]=0.
\]
For the remaining increments, observe that, under each $Q_i$, the process $\mathbf 1_{A_i}(M_t^\varphi-M_{t\wedge\tau}^\varphi)$ is a martingale. Indeed, it is the stochastic integral of the bounded predictable process $\mathbf 1_{A_i}\mathbf 1_{\{t>\tau\}}$ with respect to the bounded martingale $M^\varphi$. Consequently,
\[
\E^{Q_i}\left[\mathbf 1_{A_i}H\left((M_v^\varphi-M_{v\wedge\tau}^\varphi)-(M_u^\varphi-M_{u\wedge\tau}^\varphi)\right)\right]=0
\]
for every $i$. Summing over $i$ and combining with the stopped contribution yields $\E^Q[H(M_v^\varphi-M_u^\varphi)]=0$. Hence $M^\varphi$ is a $(Q,\mathbb F^0)$-martingale, and therefore $Q\in\mathcal P_{s,\lambda}^{\bmu}$.
\end{proof}

We next establish the basic properties of the stochastic Perron classes.

\begin{lemma}\label{lem:perron_class}
Suppose Assumption~\ref{ass:perron}\ref{item:continuous_data} holds. Fix $\bmu\in\Flow$. Then $\Sminus^{\bmu}$ and $\Splus^{\bmu}$ are nonempty, $\Sminus^{\bmu}$ is closed under finite maxima, and $\Splus^{\bmu}$ is closed under finite minima. Moreover, a function $\psi\in C_b^{1,2}(\mathbb T\times\R^d)$ belongs to $\Sminus^{\bmu}$ if and only if $\psi(T,\cdot)\le g(\cdot,\mu_T)$ and
\begin{equation}\label{eq:smooth_sub}
\partial_t\psi(t,x)+\mathcal L^{\bmu,a}\psi(t,x)+f(t,x,a,\mu_t)\ge 0,\qquad (t,x,a)\in\mathbb T\times\R^d\times A.
\end{equation}
\end{lemma}

\begin{proof}
Write $G\coloneqq\|g(\cdot,\mu_T)\|_\infty$ and $F\coloneqq\sup_{t,x,a}|f(t,x,a,\mu_t)|$. The functions $\ell(t,x)\coloneqq-G-F(T-t)$ and $w(t,x)\coloneqq G+F(T-t)$ belong to $\Sminus^{\bmu}$ and $\Splus^{\bmu}$, respectively. Indeed, the defining inequalities follow directly from $|C_{\tau,\theta}^{\bmu}|\le F(\theta-\tau)$, and for the upper class we may take $Q=P$. Thus both classes are nonempty.

We first show that $\Sminus^{\bmu}$ is closed under finite maxima. Let $w_1,\ldots,w_N\in\Sminus^{\bmu}$ and set $w\coloneqq\max_{1\le i\le N}w_i$. Clearly, $w$ is bounded and continuous and satisfies the terminal inequality. Fix $s\in\mathbb T$, $\lambda\in\mathcal P(\R^d)$, $P\in\mathcal P_{s,\lambda}^{\bmu}$, and $\tau,\theta\in\mathcal T_{s,T}$ with $\tau\le\theta$. Define the $\mathcal F_\tau^0$-measurable partition $(A_i)_{i=1}^N$ by
\[
A_i\coloneqq\left\{i=\min\left\{j:w_j(\tau,X_\tau)=w(\tau,X_\tau)\right\}\right\},\qquad i=1,\ldots,N.
\]
Applying the lower Perron inequality to each $w_i$ gives
\begin{align*}
w(\tau,X_\tau)
&=\sum_{i=1}^N\mathbf 1_{A_i}w_i(\tau,X_\tau)
\le\sum_{i=1}^N\mathbf 1_{A_i}\E^P\left[C_{\tau,\theta}^{\bmu}+w_i(\theta,X_\theta)\mid\mathcal F_\tau^P\right]\\
&\le\E^P\left[C_{\tau,\theta}^{\bmu}+w(\theta,X_\theta)\mid\mathcal F_\tau^P\right].
\end{align*}
Hence $w\in\Sminus^{\bmu}$.

Next, let $w_1,\ldots,w_N\in\Splus^{\bmu}$ and set $w\coloneqq\min_{1\le i\le N}w_i$. Then $w$ is bounded and continuous and satisfies $w(T,\cdot)\ge g(\cdot,\mu_T)$. Fix $s\in\mathbb T$, $\lambda\in\mathcal P(\R^d)$, $P\in\mathcal P_{s,\lambda}^{\bmu}$, and $\tau\in\mathcal T_{s,T}$. For each $i$, the upper Perron property provides $Q_i\in\mathcal P_{s,\lambda}^{\bmu}$ with $Q_i\equiv_\tau P$ such that
\[
w_i(\tau,X_\tau)\ge\E^{Q_i}\left[C_{\tau,\theta}^{\bmu}+w_i(\theta,X_\theta)\mid\mathcal F_\tau^{Q_i}\right],\qquad Q_i\text{-a.s.},
\]
for every $\theta\in\mathcal T_{s,T}$ with $\theta\ge\tau$. Define the $\mathcal F_\tau^0$-measurable partition $(A_i)_{i=1}^N$ by
\[
A_i\coloneqq\left\{i=\min\left\{j:w_j(\tau,X_\tau)=w(\tau,X_\tau)\right\}\right\},
\]
and let $Q(B)\coloneqq\sum_{i=1}^NQ_i(B\cap A_i)$ for $B\in\mathcal F_T^0$. By Lemma~\ref{lem:finite_pasting}, $Q\in\mathcal P_{s,\lambda}^{\bmu}$ and $Q\equiv_\tau P$. Moreover, $Q(B\cap A_i)=Q_i(B\cap A_i)$ for every $B\in\mathcal F_T^0$.

For any $\theta\in\mathcal T_{s,T}$ with $\theta\ge\tau$ and $B\in\mathcal F_\tau^0$, using $w\le w_i$ and $w=w_i$ on $A_i$, we obtain
\begin{align*}
\E^Q\left[\mathbf 1_B\left(C_{\tau,\theta}^{\bmu}+w(\theta,X_\theta)\right)\right]
&=\sum_{i=1}^N\E^{Q_i}\left[\mathbf 1_{B\cap A_i}\left(C_{\tau,\theta}^{\bmu}+w(\theta,X_\theta)\right)\right]\\
&\le\sum_{i=1}^N\E^{Q_i}\left[\mathbf 1_{B\cap A_i}\left(C_{\tau,\theta}^{\bmu}+w_i(\theta,X_\theta)\right)\right]\\
&\le\sum_{i=1}^N\E^{Q_i}\left[\mathbf 1_{B\cap A_i}w_i(\tau,X_\tau)\right]
=\E^Q\left[\mathbf 1_Bw(\tau,X_\tau)\right].
\end{align*}
Since $B\in\mathcal F_\tau^0$ is arbitrary, this proves
\[
w(\tau,X_\tau)\ge\E^Q\left[C_{\tau,\theta}^{\bmu}+w(\theta,X_\theta)\mid\mathcal F_\tau^Q\right],\qquad Q\text{-a.s.}
\]
The law $Q$ does not depend on $\theta$, and hence $w\in\Splus^{\bmu}$.

Finally, we prove the equivalence with the smooth HJB inequality~\eqref{eq:smooth_sub}. Suppose $\psi\in C_b^{1,2}(\mathbb T\times\R^d)$ satisfies the terminal inequality and~\eqref{eq:smooth_sub}. By the controlled martingale problem and the nonnegativity of the HJB residual, for any $P\in\mathcal P_{s,\lambda}^{\bmu}$ and $\tau,\theta\in\mathcal T_{s,T}$ with $\tau\le\theta$,
\begin{align*}
&\E^P\left[C_{\tau,\theta}^{\bmu}+\psi(\theta,X_\theta)\mid\mathcal F_\tau^P\right]-\psi(\tau,X_\tau)\\
&\qquad=\E^P\left[\int_{[\tau,\theta]\times A}\left(\partial_t\psi(t,X_t)+\mathcal L^{\bmu,a}\psi(t,X_t)+f(t,X_t,a,\mu_t)\right)\Lambda(dt,da)\,\middle|\,\mathcal F_\tau^P\right]\ge0.
\end{align*}
Hence $\psi\in\Sminus^{\bmu}$.

Conversely, suppose $\psi\in\Sminus^{\bmu}\cap C_b^{1,2}(\mathbb T\times\R^d)$. The terminal inequality holds by definition. Suppose, for a contradiction, that there exist $(t_0,x_0,a)\in[0,T)\times\R^d\times A$ such that
\[
r(t_0,x_0,a)\coloneqq\partial_t\psi(t_0,x_0)+\mathcal L^{\bmu,a}\psi(t_0,x_0)+f(t_0,x_0,a,\mu_{t_0})<0.
\]
By Assumption~\ref{ass:perron}\ref{item:continuous_data}, there exist a neighborhood $U$ of $(t_0,x_0)$, with compact closure in $[0,T)\times\R^d$, and $\eta>0$ such that $r(t,x,a)\le-\eta$ for all $(t,x)\in U$.

By Lemma~\ref{lem:random_start_continuation}, there exists $P\in\mathcal P_{t_0,x_0}^{\bmu}$ under which the control is constantly equal to $a$ after $t_0$. Let
\[
\theta\coloneqq\inf\{t\ge t_0:(t,X_t)\notin U\}\wedge T.
\]
Since $X$ has continuous paths and $(t_0,x_0)\in U$, we have $\theta>t_0$, $P$-a.s. The controlled martingale problem and optional sampling give
\[
\E^P\left[C_{t_0,\theta}^{\bmu}+\psi(\theta,X_\theta)\right]-\psi(t_0,x_0)
=\E^P\left[\int_{t_0}^{\theta}r(t,X_t,a)\,dt\right]
\le-\eta\E^P[\theta-t_0]<0,
\]
contradicting the lower Perron inequality~\eqref{eq:perron_lower}. Thus~\eqref{eq:smooth_sub} holds for all $t<T$, and continuity extends it to $t=T$.
\end{proof}

To establish the viscosity properties of the Perron envelopes, we first prove their semicontinuity and ordering.

\begin{lemma}\label{lemma:v_semiconts}
Suppose Assumption~\ref{ass:perron}\ref{item:continuous_data} holds and $\bmu\in\Flow$. Then $v^-\in\LSC_b(\mathbb T\times\R^d)$, $v^+\in\USC_b(\mathbb T\times\R^d)$, and $v^-\le v^+$.
\end{lemma}

\begin{proof}
Since $\Sminus^{\bmu}$ and $\Splus^{\bmu}$ consist of continuous functions, $v^-=\sup_{w\in\Sminus^{\bmu}}w$ is lower semicontinuous and $v^+=\inf_{w\in\Splus^{\bmu}}w$ is upper semicontinuous.

To establish the ordering, fix $(s,x)\in\mathbb T\times\R^d$, $\ell\in\Sminus^{\bmu}$, and $w\in\Splus^{\bmu}$. By Lemma~\ref{lem:random_start_continuation}, we may choose $P\in\mathcal P_{s,x}^{\bmu}$. Applying the upper Perron property with $\tau=s$, there exists $Q\in\mathcal P_{s,x}^{\bmu}$ such that
\[
w(s,x)\ge\E^Q\left[C_{s,T}^{\bmu}+w(T,X_T)\right].
\]
On the other hand, the lower Perron inequality under $Q$ gives
\[
\ell(s,x)\le\E^Q\left[C_{s,T}^{\bmu}+\ell(T,X_T)\right].
\]
Using $\ell(T,\cdot)\le g(\cdot,\mu_T)\le w(T,\cdot)$, we obtain $\ell(s,x)\le w(s,x)$. Since $\ell$ and $w$ were arbitrary, taking the supremum over $\Sminus^{\bmu}$ and the infimum over $\Splus^{\bmu}$ yields $v^-(s,x)\le v^+(s,x)$.

Finally, the  barriers constructed in Lemma~\ref{lem:perron_class} imply
\[
-G-F(T-s)\le v^-(s,x)\le v^+(s,x)\le G+F(T-s),
\]
where $G=\|g(\cdot,\mu_T)\|_\infty$ and $F=\sup_{t,x,a}|f(t,x,a,\mu_t)|$. Hence both envelopes are bounded.
\end{proof}

\begin{proposition}\label{prop:envelop_viscosity}
Suppose Assumption~\ref{ass:perron}\ref{item:continuous_data} holds and $\bmu\in\Flow$. Then $v^-$ is a bounded viscosity supersolution of~\eqref{eq:HJB}, $v^+$ is a bounded viscosity subsolution of~\eqref{eq:HJB}, and $v^-(T,\cdot)=v^+(T,\cdot)=g(\cdot,\mu_T)$.
\end{proposition}

\begin{proof}
For $\phi\in C^{1,2}(\mathbb T\times\R^d)$, write
\[
R^{\bmu,a}\phi(t,x)\coloneqq\partial_t\phi(t,x)+\mathcal L^{\bmu,a}\phi(t,x)+f(t,x,a,\mu_t).
\]
By Lemma~\ref{lemma:v_semiconts}, $v^-$ and $v^+$ are bounded and have the required semicontinuity. It suffices to consider strict contacts, since subtracting a positive multiple of $(t-t_0)^2+|x-x_0|^4$ from a test function touching $v^-$ from below, or adding it to one touching $v^+$ from above, makes the contact strict without changing the derivatives at $(t_0,x_0)$. All neighborhoods below are taken relative to $[0,T)\times\R^d$. When applying the controlled martingale problem locally, we may extend the test function by a smooth cutoff outside the relevant compact neighborhood.

We first prove that $v^-$ is a viscosity supersolution. Suppose, for a contradiction, that a smooth function $\phi$ touches $v^-$ strictly from below at $z_0=(t_0,x_0)$, with $t_0<T$, and
\[
\inf_{a\in A}R^{\bmu,a}\phi(z_0)>0.
\]
By Assumption~\ref{ass:perron}\ref{item:continuous_data}, there exist a neighborhood $U$ of $z_0$, with compact closure, and $\eta>0$ such that $R^{\bmu,a}\phi\ge\eta$ on $\overline U$ for every $a\in A$. Choose neighborhoods $U_1,U_2$ such that $z_0\in U_1$, $\overline U_1\subset U_2$, and $\overline U_2\subset U$. Since $v^-$ is lower semicontinuous and $\phi$ touches it strictly from below, there is a positive gap between $v^-$ and $\phi$ on the compact set $\overline U_2\setminus U_1$. By the definition of $v^-$, continuity of the functions in $\Sminus^{\bmu}$, and a finite covering argument, Lemma~\ref{lem:perron_class} yields $w\in\Sminus^{\bmu}$ and $\delta>0$ such that
\[
w>\phi+2\delta\qquad\text{on }\overline U_2\setminus U_1.
\]
Define
\[
\widetilde w(z)\coloneqq
\begin{cases}
\max\{w(z),\phi(z)+\delta\},&z\in U_2,\\
w(z),&z\notin U_2.
\end{cases}
\]
The function $\widetilde w$ is bounded and continuous, agrees with $w$ outside $U_2$, and satisfies the terminal condition. We show that $\widetilde w\in\Sminus^{\bmu}$.

Let $O_-\coloneqq\{z\in U_2:w(z)<\phi(z)+\delta\}$. By construction, $\overline O_-\subset U_1$. Fix $s\in\mathbb T$, $\lambda\in\mathcal P(\R^d)$, $P\in\mathcal P_{s,\lambda}^{\bmu}$, and $\tau,\theta\in\mathcal T_{s,T}$ with $\tau\le\theta$. Define
\[
\kappa\coloneqq\inf\{t\ge\tau:(t,X_t)\notin O_-\}\wedge T.
\]
On $\{(\tau,X_\tau)\in O_-\}$, we have $\widetilde w=\phi+\delta$ until $\kappa$. Since $R^{\bmu,a}\phi\ge\eta$ on $O_-$ for every $a\in A$, the controlled martingale problem and optional sampling give
\[
\widetilde w(\tau,X_\tau)\le\E^P\left[C_{\tau,\theta\wedge\kappa}^{\bmu}+\widetilde w(\theta\wedge\kappa,X_{\theta\wedge\kappa})\mid\mathcal F_\tau^P\right].
\]
This inequality also holds on $\{(\tau,X_\tau)\notin O_-\}$, where $\kappa=\tau$ and both sides are equal.

By continuity, $\widetilde w(\kappa,X_\kappa)=w(\kappa,X_\kappa)$.
Since $\widetilde w\ge w$, we have
\[
\begin{aligned}
&\E^P\left[
C_{\tau,\theta}^{\bmu}+\widetilde w(\theta,X_\theta)
\mid\mathcal F_\tau^P\right]
-
\E^P\left[
C_{\tau,\theta\wedge\kappa}^{\bmu}
+\widetilde w(\theta\wedge\kappa,X_{\theta\wedge\kappa})
\mid\mathcal F_\tau^P\right]\\
&\quad\ge
\E^P\left[
C_{\kappa,\theta\vee\kappa}^{\bmu}
+w(\theta\vee\kappa,X_{\theta\vee\kappa})
-w(\kappa,X_\kappa)
\mid\mathcal F_\tau^P\right]
\ge 0,
\end{aligned}
\]
where the last inequality follows from the lower Perron property of
$w$ and the tower property.
Combining this with the preceding inequality proves the lower
Perron property for $\widetilde w$, and hence
$\widetilde w\in\Sminus^{\bmu}$.
However,
\[
v^-(z_0)\ge\widetilde w(z_0)\ge\phi(z_0)+\delta>v^-(z_0),
\]
a contradiction. Thus $v^-$ is a viscosity supersolution.

We next prove that $v^+$ is a viscosity subsolution. Suppose, for a contradiction, that a smooth function $\phi$ touches $v^+$ strictly from above at $z_0=(t_0,x_0)$, with $t_0<T$, and
\[
\inf_{a\in A}R^{\bmu,a}\phi(z_0)<0.
\]
Choose $a\in A$ such that $R^{\bmu,a}\phi(z_0)<0$. By continuity, there exist a neighborhood $U$ of $z_0$, with compact closure, and $\eta>0$ such that $R^{\bmu,a}\phi\le-\eta$ on $\overline U$. As in the preceding argument, choose neighborhoods $U_1,U_2$ with $z_0\in U_1$, $\overline U_1\subset U_2$, and $\overline U_2\subset U$. Using the upper semicontinuity of $v^+$, strict contact, and the finite-minimum property in Lemma~\ref{lem:perron_class}, we obtain $w\in\Splus^{\bmu}$ and $\delta>0$ such that
\[
w<\phi-2\delta\qquad\text{on }\overline U_2\setminus U_1.
\]
Define
\[
\widetilde w(z)\coloneqq
\begin{cases}
\min\{w(z),\phi(z)-\delta\},&z\in U_2,\\
w(z),&z\notin U_2.
\end{cases}
\]
Then $\widetilde w$ is bounded and continuous, satisfies the terminal condition, and differs from $w$ only on the open set $O_+\coloneqq\{z\in U_2:w(z)>\phi(z)-\delta\}$, whose closure is contained in $U_1$. We claim that $\widetilde w\in\Splus^{\bmu}$.

Fix $s\in\mathbb T$, $\lambda\in\mathcal P(\R^d)$, $P\in\mathcal P_{s,\lambda}^{\bmu}$, and $\tau\in\mathcal T_{s,T}$. By Lemma~\ref{lem:random_start_continuation}, there exists $R\in\mathcal P_{s,\lambda}^{\bmu}$ such that $R\equiv_\tau P$ and the control equals $a$ after $\tau$, $R$-almost surely. Define
\[
\kappa\coloneqq\inf\{t\ge\tau:(t,X_t)\notin O_+\}\wedge T.
\]
Applying the upper Perron property of $w$ to $R$ at $\kappa$, we obtain $Q\in\mathcal P_{s,\lambda}^{\bmu}$ such that $Q\equiv_\kappa R$ and
\[
w(\kappa,X_\kappa)\ge\E^Q\left[C_{\kappa,\zeta}^{\bmu}+w(\zeta,X_\zeta)\mid\mathcal F_\kappa^Q\right],\qquad Q\text{-a.s.},
\]
for every $\zeta\in\mathcal T_{s,T}$ with $\zeta\ge\kappa$. Since $\kappa\ge\tau$, we have $Q\equiv_\tau P$. Moreover, the control equals $a$ on $[\tau,\kappa]$, $Q$-almost surely, because $Q$ and $R$ agree on the stopped history up to $\kappa$.

Fix $\theta\in\mathcal T_{s,T}$ with $\theta\ge\tau$. On $\{(\tau,X_\tau)\in O_+\}$, we have $\widetilde w=\phi-\delta$ until $\kappa$. Since $R^{\bmu,a}\phi\le-\eta$ on $O_+$, the controlled martingale problem and optional sampling under $Q$ yield
\[
\widetilde w(\tau,X_\tau)\ge\E^Q\left[C_{\tau,\theta\wedge\kappa}^{\bmu}+\widetilde w(\theta\wedge\kappa,X_{\theta\wedge\kappa})\mid\mathcal F_\tau^Q\right].
\]
On $\{(\tau,X_\tau)\notin O_+\}$, the inequality holds as an equality because $\kappa=\tau$.

At the exit time, $\widetilde w(\kappa,X_\kappa)=w(\kappa,X_\kappa)$.
Since $\widetilde w\le w$, we have
\[
\begin{aligned}
&\E^Q\left[
C_{\tau,\theta}^{\bmu}+\widetilde w(\theta,X_\theta)
\mid\mathcal F_\tau^Q\right]
-
\E^Q\left[
C_{\tau,\theta\wedge\kappa}^{\bmu}
+\widetilde w(\theta\wedge\kappa,X_{\theta\wedge\kappa})
\mid\mathcal F_\tau^Q\right]\\
&\quad\le
\E^Q\left[
C_{\kappa,\theta\vee\kappa}^{\bmu}
+w(\theta\vee\kappa,X_{\theta\vee\kappa})
-w(\kappa,X_\kappa)
\mid\mathcal F_\tau^Q\right]
\le 0,
\end{aligned}
\]
where the last inequality follows from the upper Perron
property of $w$ under $Q$ and the tower property.
Consequently,
\[
\widetilde w(\tau,X_\tau)
\ge\E^Q\left[
C_{\tau,\theta}^{\bmu}+\widetilde w(\theta,X_\theta)
\mid\mathcal F_\tau^Q\right].
\]
The same law $Q$ works for every $\theta\ge\tau$ and satisfies
$Q\equiv_\tau P$. Hence $\widetilde w\in\Splus^{\bmu}$. But
\[
v^+(z_0)\le\widetilde w(z_0)\le\phi(z_0)-\delta<v^+(z_0),
\]
a contradiction. Thus $v^+$ is a viscosity subsolution.

Finally, we verify the terminal conditions. Fix $x_0\in\R^d$ and $\varepsilon>0$. By continuity of $g(\cdot,\mu_T)$, choose $r>0$ such that $|g(x,\mu_T)-g(x_0,\mu_T)|<\varepsilon$ whenever $|x-x_0|<r$. Set $\chi(x)\coloneqq1-\exp(-|x-x_0|^2/r^2)$ and choose $M,K>0$ such that
\[
M(1-e^{-1})\ge2\|g(\cdot,\mu_T)\|_\infty+\varepsilon,\qquad K\ge M\sup_{t,x,a}|\mathcal L^{\bmu,a}\chi(t,x)|+\sup_{t,x,a}|f(t,x,a,\mu_t)|.
\]
Define
\[
\ell(t,x)\coloneqq g(x_0,\mu_T)-\varepsilon-M\chi(x)-K(T-t),\qquad
u(t,x)\coloneqq g(x_0,\mu_T)+\varepsilon+M\chi(x)+K(T-t).
\]
These functions belong to $C_b^{1,2}(\mathbb T\times\R^d)$ and satisfy $\ell(T,\cdot)\le g(\cdot,\mu_T)\le u(T,\cdot)$, as well as $R^{\bmu,a}\ell\ge0$ and $R^{\bmu,a}u\le0$ for every $a\in A$. The controlled martingale problem and optional sampling therefore imply $\ell\in\Sminus^{\bmu}$ and $u\in\Splus^{\bmu}$, where for $u$ we may take $Q=P$. By the definitions of $v^-$ and $v^+$ and Lemma~\ref{lemma:v_semiconts},
\[
g(x_0,\mu_T)-\varepsilon\le v^-(T,x_0)\le g(x_0,\mu_T)\le v^+(T,x_0)\le g(x_0,\mu_T)+\varepsilon.
\]
Letting $\varepsilon\downarrow0$ proves $v^-(T,x_0)=v^+(T,x_0)=g(x_0,\mu_T)$ and completes the proof.
\end{proof}

\begin{proof}[Proof of Theorem~\ref{thm:dual_attainment}]
By Proposition~\ref{prop:envelop_viscosity}, $v^+$ is a viscosity subsolution and $v^-$ is a viscosity supersolution of~\eqref{eq:HJB} with the same terminal value. Assumption~\ref{ass:perron}\ref{item:comparison} therefore gives $v^+\le v^-$, which, together with Lemma~\ref{lemma:v_semiconts}, yields $v^-=v^+=:v$. Since $v^-\in\LSC_b(\mathbb T\times\R^d)$ and $v^+\in\USC_b(\mathbb T\times\R^d)$, their common value $v$ is bounded and continuous. Moreover, $v(T,\cdot)=g(\cdot,\mu_T)$, and $v$ is the unique bounded continuous viscosity solution of~\eqref{eq:HJB} by the comparison principle.

Finally, we verify the lower Perron property~\eqref{eq:perron_lower} for $v$. By \cite[Proposition~4.1]{BayraktarSirbu2012}, there exists a sequence $(u_n)_{n\in\mathbb N}\subset\Sminus^{\bmu}$ such that $v^-=\sup_{n\in\mathbb N}u_n$. For each $n\in\mathbb N$, set $w_n\coloneqq\max\{u_1,\ldots,u_n\}$, which belongs to $\Sminus^{\bmu}$ by Lemma~\ref{lem:perron_class}. Thus $(w_n)_{n\in \mathbb N}$ increases to $ v$ pointwise. Since $w_1\le w_n\le v$ and both $w_1$ and $v$ are bounded, the sequence $(w_n)_{n\in\mathbb N}$ is uniformly bounded.

For every $s\in\mathbb T$, $\lambda\in\mathcal P(\R^d)$, $P\in\mathcal P_{s,\lambda}^{\bmu}$, and $\tau,\theta\in\mathcal T_{s,T}$ with $\tau\le\theta$, applying~\eqref{eq:perron_lower} to each $w_n$ and using conditional dominated convergence yield
\[
v(\tau,X_\tau)\le\E^P\left[C_{\tau,\theta}^{\bmu}+v(\theta,X_\theta)\mid\mathcal F_\tau^P\right],\qquad P\text{-a.s.}
\]
Together with $v(T,\cdot)=g(\cdot,\mu_T)$, this proves $v\in\Sminus^{\bmu}$.
\end{proof}

\begin{proof}[Proof of Proposition~\ref{prop:dual_attainment}]
By Theorem~\ref{thm:dual_attainment}, $v^{\bmu}\in\Sminus^{\bmu}\subseteq\D_\rho^{\bmu}$. Weak duality therefore gives
\[
D_\rho(v^{\bmu})\le\sup_{\psi\in\D_\rho^{\bmu}}D_\rho(\psi)\le\inf_{P\in\Pcal_\rho^{\bmu}}J^{\bmu}(P).
\]
To establish the reverse inequality, we first construct a sequence of upper Perron functions converging pointwise to $v^{\bmu}$. For each rational number $c$, the open set $\{v^{\bmu}<c\}$ is the union of the open sets $\{w<c\}$ over $w\in\Splus^{\bmu}$, since $v^{\bmu}=v^+$. By second countability, each such open cover admits a countable subcover. Collecting these functions over all rational $c$ gives a sequence $(u_n)_{n\in\mathbb N}\subset\Splus^{\bmu}$ such that $v^{\bmu}=\inf_{n\in\mathbb N}u_n$. Set $w_n\coloneqq\min\{u_1,\ldots,u_n\}$. By Lemma~\ref{lem:perron_class}, $w_n\in\Splus^{\bmu}$ for every $n$, and  $(w_n)_{n\in \mathbb N}$ decreases to $v^{\bmu}$ pointwise.
In particular, $(w_n)_{n\in\mathbb N}$ is uniformly bounded.

By Lemma~\ref{lem:random_start_continuation}, there exists $P^0\in\Pcal_\rho^{\bmu}$. For each $n$, applying the upper Perron property of $w_n$ to $P^0$ at $\tau=0$ yields $Q_n\in\Pcal_\rho^{\bmu}$ with $Q_n\equiv_0 P^0$ such that
\[
w_n(0,X_0)\ge\E^{Q_n}\left[C_{0,T}^{\bmu}+w_n(T,X_T)\mid\mathcal F_0^{Q_n}\right],\qquad Q_n\text{-a.s.}
\]
Since $w_n(T,\cdot)\ge g(\cdot,\mu_T)$ and $X_0$ has distribution $\rho$ under $Q_n$, taking expectations gives
\[
\inf_{P\in\Pcal_\rho^{\bmu}}J^{\bmu}(P)\le J^{\bmu}(Q_n)
\le\int_{\R^d}w_n(0,x)\,\rho(\dd x).
\]
By dominated convergence,
\[
\inf_{P\in\Pcal_\rho^{\bmu}}J^{\bmu}(P)
\le\lim_{n\to\infty}\int_{\R^d}w_n(0,x)\,\rho(\dd x)
=D_\rho(v^{\bmu}).
\]
Combining this with weak duality proves
\[
\inf_{P\in\Pcal_\rho^{\bmu}}J^{\bmu}(P)
=\sup_{\psi\in\D_\rho^{\bmu}}D_\rho(\psi)
=D_\rho(v^{\bmu}),
\]
and hence the dual supremum is attained at $v^{\bmu}$.
\end{proof}

\begin{proof}[Proof of Proposition \ref{prop:example_degenrate}]
Since $A$ is compact, and the coefficients are bounded and continuous, Assumption \ref{ass:perron}  holds due to Remark \ref{rmk:continuity+comparison}.

We   prove Items \ref{item:nash_example} and \ref{item:value_example} together.
The definitions of $X^*$, $\eta$, and $\gamma^*$ imply that $X^*$ satisfies
\[
\dd X_t^*=\overline{\sigma}\one_{\{t<\eta\}}\dd W_t
=\overline{\sigma}\one_{\{X_t^*\ne0\}}\dd W_t,
\]
which implies that $P^*\in\Pcal_\rho^{\bmu^*}$. Since $X^*$ has continuous paths, its marginal flow $\bmu^*$ belongs to $\Flow$.

Before verifying the optimality of $P^*$, we first show $\psi^*$ is a bounded  viscosity solution of the HJB equation \eqref{eq:HJB} associated with $\bmu^*$.
It is clear from the definition of $\psi^*$ that $\psi^*$ is bounded and  continuous, and is Lipschitz continuous in $x$, uniformly in $t$.
Observe that the distribution of $(X_0,W)$ is invariant under
$(X_0,W)\mapsto(-X_0,-W)$, and this transformation preserves $\eta$
and changes $X^*$ to $-X^*$. Hence for all $t\in [0,T]$, $\mu_t^*$ is symmetric.
This along with the oddness of $h$ implies that  $k(\mu_T^*)=0$ and hence 
$g(x,\mu^*_T)=|x|\wedge1= \psi^*(T,x)$ for all $x\in \R$. 

To verify the viscosity property of $\psi^*$ on $[0,T)\times \R$, the Feynman–Kac formula gives $\partial_\tau H=(\overline{\sigma}^2/2) \partial_{rr} H$, and hence $H$ is smooth for 
all $\tau>0$.  Writing $s=\overline{\sigma}\sqrt\tau$,
differentiating $H$ gives
\begin{equation}\label{eq:H-derivatives}
\begin{aligned}
\partial_r H (\tau,r)
 &=\Phi\left(\frac{1-r}{s}\right)
   +\Phi\left(\frac{1+r}{s}\right)-1,\\
\partial_{rr} H(\tau,r)
 &=\frac1s\left[
   \varphi\!\left(\frac{1+r}{s}\right)
   -\varphi\!\left(\frac{1-r}{s}\right)\right],
\end{aligned}
\end{equation}
where $\Phi$ and $\varphi$ denote the standard normal
distribution function and density, respectively.
Thus $\partial_{rr} H(\tau,r)<0$ for $r>0$.

At points with $t<T$ and $x\ne0$,   $\psi^*_{xx}<0$ and hence 
$$
\partial_t \psi^*+\min_{a\in [0,\overline{\sigma}]}\frac{a^2}{2}\partial_{xx}\psi^* = \partial_t\psi^*+\frac{\overline{\sigma}^2}{2}\partial_{xx}\psi^*=0.
$$ The HJB therefore holds
classically there.  
To show the subsolution property 
at $x=0$, observe that  
\begin{equation}\label{eq:kink-slopes}
 \partial_x^+\psi^*(t,0)=\kappa(t),\qquad
 \partial_x^-\psi^*(t,0)=-\kappa(t),\qquad
 \kappa(t)\coloneqq2\Phi\left(\frac1{\overline{\sigma}\sqrt{T-t}}\right)-1>0.
\end{equation}
Thus there exists no $C^{1,2} (\mathbb T\times \R)$ function touching $\psi^*$ from above at $(t,0)$,
since any such function would need to have a spatial derivative both at least 
$\kappa(t)$ and at most $-\kappa(t)$. Hence, the subsolution property holds vacuously.
To show the supersolution property 
at $x=0$, 
let $\phi\in C^{1,2} (\mathbb T\times \R)$ touch  $\psi^*$ from below at
$(t_0,0)$ with $0\le t_0<T$. 
Since $\psi^*(t,0)=0$ for all $t\in\mathbb T$, the touching condition implies
$\partial_t\varphi(t_0,0)\le0$, where equality holds if $t_0>0$.
Since $0\in A$, it follows that
\[
\partial_t\varphi(t_0,0)
+\min_{a\in[0,\overline{\sigma}]}
\frac{a^2}{2}\partial_{xx}\varphi(t_0,0)
\le\partial_t\varphi(t_0,0)\le0.
\]
Thus the supersolution property holds at $(t,0)$.
 Consequently, $\psi^*$ is a bounded continuous viscosity solution to the HJB equation associated with $\bmu^*$.
By the viscosity comparison principle in Assumption \ref{ass:perron}, the viscosity solution is unique, and hence $\psi^*=v^{\bmu^*}$ 
due to Theorem \ref{thm:dual_attainment}.
By \eqref{eq:kink-slopes}, $\psi^*(t,\cdot)$ is not differentiable at $0$ for $t<T$. The same holds at $t=T$, since
$\psi^*(T,x)=|x|\wedge 1$. This proves 
Item \ref{item:value_example}.

To prove Item  \ref{item:nash_example}, it remains to show that 
$(X^*,\gamma^*)$ is  optimal   for the fixed mean field flow $\bmu^*$. 
Observe that 
for any $x\not =0$, 
define
$\eta^x \coloneqq \inf\{t\ge0 \mid x+\overline{\sigma}W_t=0\}$, 
then 
$Y^x_t= x+\overline{\sigma}W_{t\wedge\eta^x}$ is an absorbed Brownian motion at $0$. 
By \cite[Problem 8.6, p.~97]{karatzas1991brownian}, 
$Y_T^x$ has a density on $\R\setminus \{0\}$  given by
$$
q(y)=\one_{\{xy>0\}}[p(y-x)-p(y+x)],
$$
where 
$ p(z)\coloneqq \frac{1}{\overline{\sigma}\sqrt{2\pi T}} 
\exp\left(-\frac{z^2}{2\overline{\sigma}^2T}\right)$ for all $z\in \R$.
Consequently, conditioning on an initial state $x> 0$, 
\begin{align*}
\E^x[g(X^*_T,\mu^*_T)] &=\E^x[|X^*_T|\wedge 1]
=\int_0^\infty (y\wedge 1) (p(y-x)-p(y+x))\dd y
\\
&
=\int_0^\infty (y\wedge 1) (p(y-|x|)-p(y+|x|))\dd y
=\int_\R \ell(y)  p(y-|x|)\dd y
\\
&=H(T,|x|)=\psi^*(0,x)=v^{\bmu^*}(0,x),
\end{align*}
where the last identity used $\psi^*=v^{\bmu^*}$. 
The same computation shows that the identity also holds for $x<0$.  
Integrating the identity with respect to $\rho$ and using Proposition \ref{prop:dual_attainment} show that 
$J^{\bmu^*}(P^*)=D_\rho (v^{\bmu^*})= \inf_{P\in \Pcal_\rho^{\bmu^*}}J^{\bmu^*}(P),
$ 
which yields the optimality of $P^*$. This proves that 
$(\bmu^*,X^*,\gamma^*)$ is an MFE, which along with Theorem \ref{thm:necessary_condition} proves 
 Item  \ref{item:nash_example}.

For Item~\ref{item:attainment_example}, Proposition~\ref{prop:dual_attainment} and the identity $\psi^*=v^{\bmu^*}$ show that $\psi^*$ attains the dual maximum. Let $w\in\D_\rho^{\bmu^*}$. Apply the dual inequality~\eqref{eq:stochastic_dual} under $P^*$ from $0$ to $T$ and condition on $X_0$. Since the running cost is zero,
\[
w(0,X_0)
\le \E^{P^*}[w(T,X_T)\mid X_0]
\le \E^{P^*}[g(X_T,\mu_T^*)\mid X_0]
=\psi^*(0,X_0),\qquad P^*\text{-a.s.}
\]
The second inequality is the terminal constraint on $w$; the equality follows from terminal contact and the martingale property in Item~\ref{item:nash_example}. If $w$ is a maximizer, then $D_\rho(w)=D_\rho(\psi^*)$, so the nonnegative difference $\psi^*(0,X_0)-w(0,X_0)$ has expectation zero. Thus $w(0,\cdot)=\psi^*(0,\cdot)$ $\rho$-almost everywhere. If $w(0,\cdot)$ is continuous, equality holds on the whole support of $\rho$, namely $[-1,1]$. By~\eqref{eq:kink-slopes}, $\psi^*(0,\cdot)$ has distinct one-sided derivatives at zero. Hence $w(0,\cdot)$ cannot be differentiable there.
\end{proof}

\subsection{Proofs of Proposition \ref{prop:vis_subsolution_dual}, Theorem \ref{thm:viscosity_verification} and    Proposition \ref{prop:tracking}}

\begin{proof}
[Proof of Proposition \ref{prop:vis_subsolution_dual}]

It suffices to verify the submartingale property \eqref{eq:stochastic_dual}  for $u$.
Fix   $P\in \mathcal P_\rho$, and $t\in(0,T]$.  By  Theorem \ref{thm:dual_attainment},
the  unique viscosity solution 
$w^t\in C_b([0,t]\times\R^d) $ of
\begin{equation}\label{eq:appendix-truncated-hjb}
\partial_r w(r,x)+\inf_{a\in A}\{\Lcal^a w(r,x)+f(r,x,a)\}=0,
\qquad w(t,x)=u(t,x),
\end{equation}
  belongs to the lower stochastic Perron class for the truncated problem
and hence  is a feasible dual function.  
The restriction of $u$ to $[0,t]\times\R^d$ is a viscosity subsolution of
\eqref{eq:appendix-truncated-hjb} with the same terminal condition. The viscosity comparison principle   gives
$u\le w^t$ on  $ [0,t]\times\R^d$.
 Since the restriction of $P$ to the state and control coordinates on $[0,t]$ is
a feasible primal variable for the truncated problem, for all  $0\le r\le t\le T$,
\begin{equation}\label{eq:appendix-deterministic-inequality}
\begin{aligned}
u(r,X_r)&\le w^t(r,X_r) 
 \le\E^P \left[C_{r,t}+w^t(t,X_t)\mid\F_r^P\right]
 =\E^P \left[C_{r,t}+u(t,X_t)\mid\F_r^P\right].
\end{aligned}
\end{equation}
Thus $Z_t\coloneqq C_{0,t}+u(t,X_t)$ is a bounded continuous $P$-submartingale.
The optional sampling theorem 
\cite[Theorem 1.3.22, pp.~19--20]{karatzas1991brownian}
gives $Z_\tau\le\E^P[Z_\theta\mid\F_\tau^P]$ for all
canonical stopping times $\tau\le\theta$.   Subtracting the
$\F_\tau^P$-measurable variable $C_{0,\tau}$ proves the required dual
inequality \eqref{eq:stochastic_dual}. 
\end{proof}

\begin{proof}
[Proof of Theorem \ref{thm:viscosity_verification}]
By   It\^o's formula, 
$P^*\in \mathcal P_{\delta_{x_0}}$. By  Proposition \ref{prop:vis_subsolution_dual},  $U\in \D_{\delta_{x_0}}$, which along with Proposition \ref{prop:weak_duality_stochastic} implies that 
\begin{equation}
\label{eq:lowercost}
 U(0,x_0)=D_{\delta_{x_0}}(U)\le J(P^*).
\end{equation}

The proof of \cite[Theorem 4.1]{gozzi2005corrected},
in particular Equation (19) and the subsequent inequalities (along with  their corrected proofs  in 
\cite[Equations (3)-(4)]{gozzi2010erratum}),
yields for all $s\in (0,T)$,
\begin{equation}
 \label{eq:upperestimate}
 \E^{\mathbb P}[U(T,X_T^*)]-\E^{\mathbb P}[U(s,X^*_s)]
 \le\E^{\mathbb P}\int_s^T
 \left[\alpha_t+b(t,X_t^*,a_t^*)^{\mathsf T}  p_t
       +\tfrac12\Tr[\sigma\sigma^{\mathsf T} (t,X_t^*,a_t^*)M_t]\right]\dd t.
\end{equation}
By the continuity of $U$,  the path continuity of $X^*$, and the boundedness of $b$ and $\sigma$, 
the dominated convergence theorem implies 
\eqref{eq:upperestimate} holds with $s=0$.
Adding the running cost and using $U(T,\cdot)=g$ and \eqref{eq:viscosity_verification} yields
\begin{equation}
 J(P^*)-U(0,x_0)\le \E^{\mathbb P} \left[\int_0^T 
\left(
 \alpha_t + H(t,X_t^*,p_t,M_t,a_t^*)\right)
 \dd t\right]\le0.
 \label{eq:uppercost}
\end{equation}
Combining \eqref{eq:lowercost} with \eqref{eq:uppercost} gives
$ 
 D_{\delta_{x_0}}(U)= U(0,x_0)= J(P^*).
 $  
\end{proof}

    \begin{proof}[Proof of Proposition \ref{prop:tracking}]
   On $E$, the diffusion matrix is
$\sigma_0^2 I_E$ and the inward drift $\alpha^*$ is bounded and Borel. 
Hence the martingale problem is well
posed for each $y\in E$ by \cite[Theorem~7.2.1]{stroock2007multidimensional}.
By \cite[Theorem~6.2.2]{stroock2007multidimensional}, the solution laws
$(\mathbb Q_y)_{y\in E}$ form a Borel strong Markov family. 

\textbf{Step 1: Optimality of $P^*$ and $\psi$.}
We first show that $\psi$ is a feasible dual function and use it to verify the optimality of $P^*$.
 Set $\widetilde g(x)=G(|P_Ex|)$. Under any $P\in\mathcal P_{t,x}$,
the projected state has drift  of norm at most one   and volatility $\sigma_0$ on $E$.
By the corollary  to 
\cite[Theorem~2.1]{Ikeda1977ACT},  the inward feedback $\alpha^*$ minimises the projected terminal cost.
Under this feedback the projected state has law $\mathbb Q_{P_Ex}$ in the remaining time, so
\[
   \inf_{P\in\mathcal P_{t,x}}\mathbb E^P[\widetilde g(X_1)]
   =\mathbb E^{\mathbb Q_{P_Ex}}[G(|Y_{1-t}|)]=\psi(t,x).
\]
Since $\widetilde g$ is bounded and continuous and the state 
coefficients satisfy Assumption \ref{ass:perron},  Theorem~\ref{thm:dual_attainment} and Remark~\ref{rmk:value_function_perron}
 give the submartingale inequality 
\eqref{eq:stochastic_dual}
 for $\psi$.
The controlled laws and running cost are the
same for both problems. Since $\psi(1,x)=\widetilde g(x)\le g(x)$ for
every $x\in \R^d$,  $\psi\in\mathcal D_{\delta_{x_0}}$.

Under $\mathbb Q_{x_0}$, It\^o's formula applied to test functions
restricted to $E$ shows that  $P^*\in\mathcal P_{\delta_{x_0}}$. As $X_1^*\in E$ almost surely,
\[
   J(P^*)=\mathbb E^{\mathbb Q_{x_0}}[G(|X_1^*|)]
         =\psi(0,x_0)=D_{\delta_{x_0}}(\psi).
\]
Proposition~\ref{prop:stochastic-verification} now yields optimality of
$P^*$ and $\psi$ for \eqref{eq:primal_problem} and  \eqref{eq:dual_max},   respectively.

\textbf{Step 2: Connection of $\psi$ and $V$.}
We then prove that $\psi$ agrees with the value function only on $[0,1]\times E$.
Since $\widetilde g\le g$, comparison of the two terminal payoffs gives
$\psi(t,x)\le V(t,x)$ for every $(t,x)$. 
If $x\in E$, the feedback control $\alpha^*$ 
attains this bound over the remaining horizon. If $t=1$ and $x\notin E$,
by the strict monotonicity of $G$, 
  $g(x)\ge G(|x|)>G(|P_Ex|)$,
  thus $V(1,x)>\psi(1,x)$ for all $x\notin E$. It remains to prove strict inequality
when $t<1$ and $x\notin E$.

Fix $t\in [0,1)$, $x\notin E$, and $P\in\mathcal P_{t,x}$. 
To prove   $V(t,x)>\psi(t,x)$, we apply a squared-radius comparison to
the projected state $U_s=P_E X_s$  as in the proof of
\cite[Theorem~2.1]{Ikeda1977ACT}, and separately track the orthogonal
displacement $Z_s=P_E^\perp X_s$  with  $P^\perp_E\coloneqq I-P_E$. Note that under $P$,  
\begin{equation}
\label{eq:U_Z}
 \dd U_s=P_Eu_s\,\dd s+\sigma_0\,\dd W_s^E,\qquad
 \dd Z_s=  v_s\,\dd s
\end{equation}
where $u_s=\int_A a\,q_s(da)$ and  $v_s=P^\perp_E u_s$. 
Let  
$R_s=|U_s|$,
 $e_s=U_s/R_s$ when $R_s>0$ and set $e_s$ equal to a fixed unit
vector of $E$ when $R_s=0$. Then
$\beta_s=\int_t^s e_q^\top dW_q^E$ is a one-dimensional Brownian motion,
since its quadratic variation is $s-t$. Applying  It\^o's formula to $S_s=|U_s|^2$ gives
\begin{equation}
\label{eq:squared_norm_P}
 \dd S_s=(k\sigma_0^2+2U_s^\top P_Eu_s)\,\dd s+2\sigma_0\sqrt{S_s}\,\dd \beta_s,\qquad S_t=|P_Ex|^2.
\end{equation} 
On the same space, consider the following SDE driven by the Brownian motion   $\beta$: 
\begin{equation}
\label{eq:squared_norm_a*}
 \dd S_s^*= (k\sigma_0^2-2\sqrt{S_s^*})\,\dd s+2\sigma_0\sqrt{S_s^*}\,\dd \beta_s,\qquad S_t^*=|P_Ex|^2.
\end{equation}
The SDE \eqref{eq:squared_norm_a*} admits a weak solution given by the squared norm of the solution to 
$\dd Y_s=\alpha^*(Y_s)\,\dd s+\sigma_0\,\dd W_s^E$ with $Y_t = P_Ex$.  
Moreover, as pointed out  in  \cite[p.~626] {Ikeda1977ACT}, 
the pathwise uniqueness holds for 
\eqref{eq:squared_norm_a*}.
Hence, by the Yamada--Watanabe theorem
\cite[Corollary~5.3.23]{karatzas1991brownian},  
\eqref{eq:squared_norm_a*} has   a strong solution
driven by the given $\beta$, which is unique in law. In particular, $R_s^*\coloneqq \sqrt{S_s^*}$
has the law of $|Y_{s-t}|$ under $\mathbb Q_{P_Ex}$ as a process on
$[t,1]$.

 Since $|P_Eu_s|\le1$, by the Cauchy–Schwarz inequality,  $2U_s^\top  P_Eu_s\ge -2|U_s|=  -2\sqrt{S_s}$.
Thus the SDE \eqref{eq:squared_norm_P}  has drift at least
$k\sigma_0^2-2\sqrt{S_s}$, and both  \eqref{eq:squared_norm_P} and \eqref{eq:squared_norm_a*} have diffusion coefficient
$z\mapsto2\sigma_0\sqrt z$. The scalar comparison theorem
\cite[Theorem~1.1]{Ikeda1977ACT}
gives 
$S_s^*\le S_s$ and hence $R_s^*\le R_s$ for all $s\in[t,1]$,  $P$-a.s.

We now prove that there exists $\epsilon>0$, independent of $P\in\mathcal P_{t,x}$,  such that  $\mathbb E^P[g(X_1)]\ge\psi(t,x)+\epsilon$.
To this end, write
$r=|P^\perp_E x|>0$ and $a=t+\tfrac12\min\{1-t,r\}<1$.  Define the event
$B=\{1\le R_s^*\le2\ \text{for all }s\in[a,1]\}.
$
The uniqueness in law of \eqref{eq:squared_norm_a*} implies that  for all $P  \in\mathcal P_{t,x}$,
$$
P(B)=  
 \mathbb Q_{P_Ex} \left(1\le |Y_u|\le 2
\ \text{for all }u\in[a-t,1-t]\right)\eqqcolon p>0,
$$
where the inequality used that  by Girsanov's theorem, the law of $(Y_u)_{u\in [a-t,1-t]}$  is equivalent to the law of 
$(P_Ex+\sigma_0 W_u^E)_{u\in [a-t,1-t]}$.

The above comparison result shows that,  $P$-a.s.~on $B$,   $R_u\ge R^*_u\ge 1$ for every $u\in[a,1]$. 
Using \eqref{eq:squared_norm_P} and
\eqref{eq:squared_norm_a*},
   It\^o's formula, and  $U_s=R_se_s$
yields 
\[
\begin{aligned}
\dd R_s
 &=\left(\frac{\kappa}{R_s}+e_s^\top  P_Eu_s\right)\dd s+\sigma_0\,\dd \beta_s,\quad 
\dd R_s^*
  =\left(\frac{\kappa}{R_s^*}-1\right)\dd s+\sigma_0\,\dd\beta_s,
\end{aligned}
\]
 where $\kappa=(k-1)\sigma_0^2/2$. 
Thus  
 $s\mapsto D_s\coloneqq R_s-R_s^*$ is absolutely continuous, and satisfies  
\begin{align}
\label{eq:dynamic_D}
 D'_s=-\frac{\kappa D_s}{R_sR_s^*}+1+e_s^\top  P_Eu_s
       \ge -\kappa D_s
       +1- |P_Eu_s|,
\quad 
\textnormal{for a.e.~$s\in[a,1]$},
       \end{align}
The orthogonal decomposition 
$u_s =v_s+ P_E u_s$  and $|u_s|\le 1$ yield $|P_Eu_s|^2+|v_s|^2=|u_s|^2\le 1$, 
and hence 
$1-|P_Eu_s|\ge 1- \sqrt{1-|v_s|^2} \ge |v_s|^2/2
$.
This along with  
\eqref{eq:dynamic_D} 
and 
$D_a\ge 0$
yields
$D_1\ge(c/2)\int_a^1|v_s|^2\,ds$,
where 
$c=e^{-\kappa L}$ and $L=1-a$. 
The orthogonal decomposition  of $X_1=P_E X_1+Z_1$
and 
$R_1=|P_E X_1|$ yield 
$|X_1|^2=|Z_1|^2+(R_1)^2$. This along with 
  $R_1+R_1^*\ge2$ on $B$ and the estimate for $D_1$ implies that 
$|X_1|^2-(R_1^*)^2
=|Z_1|^2+(R_1-R_1^*)(R_1+R_1^*)
 \ge |Z_1|^2+c\ell$, with $\ell \coloneqq \int_a^1|v_s|^2\,\dd s$. Since $Z_a=Z_1-\int_a^1v_s\,\dd s$ given by   \eqref{eq:U_Z},  applying the Cauchy–Schwarz inequality twice yields  
\[
|Z_a|\le |Z_1|+\sqrt{L \ell}
=|Z_1|+\sqrt{L/c}\,\sqrt{c\ell}
\le \sqrt{1+L/c}\,\sqrt{|Z_1|^2+c\ell}.
\]
Hence $ |X_1|^2-(R_1^*)^2\ge \frac{c|Z_a|^2}{c+L}$.
Since \(|Z_t|=r\), \(|v_s|\le1\), and \(a-t\le r/2\),
$ 
|Z_a|\ge |Z_t|-\int_t^a|v_s|\,ds
\ge r-(a-t)\ge r/2,
$ which gives  $|X_1|^2-(R_1^*)^2\ge m\coloneqq \frac{cr^2}{4(c+L)}>0$. 
Since $G$ is continuous and   strictly increasing,  
$\delta=\min_{1\le q\le2}\{G(\sqrt{q^2+m})-G(q)\}>0$.
Thus by \eqref{eq:g_tracking} and the radial comparison, $g(X_1)-G(R_1^*)\ge 0$ $P$-a.s. Moreover, on $B$, $g(X_1)-G(R_1^*)\ge G(\sqrt{m+|R^*_1|^2})-G(R_1^*)\ge \delta$. Therefore, taking expectations yields 
\[
 \mathbb E^P[g(X_1)]\ge
  \mathbb E^P[G(R_1^*)]+p\delta
  =\mathbb E^{Q_{P_Ex}} [G(|Y_{1-t}|)]+p\delta=
 \psi(t,x)+p\delta .
\]
Both $p$ and $\delta$ are independent of $P$. Taking the infimum over
$\mathcal P_{t,x}$ proves $V(t,x)>\psi(t,x)$.
\end{proof}

\bibliographystyle{plain}
\bibliography{references}

\end{document}